\documentclass[11pt,leqno]{amsart}

\usepackage{latexsym,enumerate,graphicx}
\usepackage{amsmath,amsthm,amsopn,amstext,amscd,amsfonts,amssymb}
\usepackage[T1]{fontenc}
\usepackage{fullpage,yhmath}
\makeatletter
\renewcommand\subsection{\@startsection{subsection}{2}%
  {\z@}%
  {-3.25ex\@plus -1ex \@minus -.2ex}
  {1.5ex \@plus .2ex}
  {\normalfont\scshape\normalsize}}
\makeatother
\usepackage{hyperref}
\usepackage{eucal}
\usepackage{color}
\usepackage{verbatim}
\usepackage[normalem]{ulem}
\usepackage{frcursive}
\usepackage{tikz}
\usepackage{cleveref}

\numberwithin{equation}{section}
\newtheorem*{main}{Main Theorem}
\newtheorem{theorem}{Theorem}
\newtheorem{lemma}{Lemma}
\newtheorem{corollary}{Corollary}
\newtheorem{proposition}{Proposition}

\newtheorem{remark}{Remark}

\theoremstyle{remark}

\newtheorem{example}{Example}

\numberwithin{theorem}{section}
\numberwithin{corollary}{section}
\numberwithin{lemma}{section}
\numberwithin{definition}{section}
\numberwithin{proposition}{section}
\numberwithin{remark}{section}

\newcommand{\eps}{\varepsilon}

\newcommand{\autov}{\sigma_1(\Omega)}
\newcommand{\BR}{B_R}

\newcommand{\R}{\mathbb R}

\newcommand{\medint}{-\kern  -,375cm\int}

\newcommand{\dist}{\mathop{\mathrm{dist}}\nolimits}
\newcommand{\divergence}{\mathop{\mathrm{div}}\nolimits}
\newcommand{\tr}{{\mathop{\mathrm{tr}}\nolimits}}

\newcommand{\dom}{\Omega}

\newcommand{\diam}{\mathop{\mathrm{diam}}\nolimits}

\newcommand{\Problem}{\begin{cases}
    \det D^2 u = \alpha u^2 +1 & \text{in } \dom \\
    u = 0 & \text{on } \partial \dom \\
    u \text{ convex } & \text{in } \dom
\end{cases}}

\makeatletter
\@namedef{subjclassname@2020}{  \textup{2020} Mathematics Subject Classification}
\makeatother

\begin{document}
\title[A Kohler-Jobin inequality for the Monge--Amp\`ere eigenvalue]{Isoperimetric monotonicity and a Kohler-Jobin inequality for the Monge--Amp\`ere eigenvalue}

\author{Gabriele Ala$^1$}
\footnotetext[1]
{\textsc{Dipartimento di Matematica e Informatica, Universit\`a degli Studi di Catania, viale Andrea Doria 6, 95125 Catania, Italy.}
\noindent\textit{Email address:} {\tt gabriele.ala@phd.unict.it}}

\author{Barbara Brandolini$^2$}
\footnotetext[2]
{\textsc{Dipartimento di Matematica e Informatica, Universit\`a degli Studi di Palermo, via Archirafi 34, 90123 Palermo, Italy.}
\noindent\textit{Email address:} {\tt barbara.brandolini@unipa.it}}

\author{Andrea Intrabartolo$^3$}
\footnotetext[3]
{\textsc{Dipartimento di Matematica e Informatica, Universit\`a degli Studi di Catania, viale Andrea Doria 6, 95125 Catania, Italy.}
\noindent\textit{Email address:} {\tt andrea.intrabartolo@phd.unict.it}}

\setcounter{tocdepth}{1}

\begin{abstract}
Let $\Omega\subset\R^2$ be a bounded, uniformly convex domain with smooth boundary, and let $\sigma_1(\Omega)$ be its Monge--Amp\`ere eigenvalue. Following the original method of Kohler-Jobin, for $\alpha<\sigma_1(\Omega)$ we introduce a generalized torsional rigidity $Q(\alpha,\Omega)$, associated with the problem $\det D^2u=1+\alpha u^2$ in $\Omega$, $u=0$ on $\partial\Omega$, and we prove that the radius $R(\alpha)$ of the disk having the same generalized torsional rigidity as $\Omega$ is nondecreasing in $\alpha\in[0,\sigma_1(\Omega))$. As a consequence,
\[
\sigma_1(\Omega)\le\sigma_1(B_{R(\alpha)})\le\sigma_1(\Omega^\sharp)\qquad\text{for every }\alpha\in[0,\sigma_1(\Omega)),
\]
where $\Omega^\sharp$ is the disk with the same area as $\Omega$. For $\alpha=0$ this is the Kohler-Jobin inequality for the Monge--Amp\`ere eigenvalue, for $\alpha>0$ it is sharper, and equality holds only for ellipses. We also obtain comparison results for the $L^3$ and $L^\infty$ norms of the solutions, and reverse Chiti type inequalities for the Monge--Amp\`ere eigenfunctions. The proof relies on a reverse Saint-Venant inequality for a translated problem and on a weighted, conditional version of Abel's summation formula.


\end{abstract}

\maketitle


\section{Introduction}

Two shape functionals of major physical and analytical interest are the first eigenvalue $\lambda_1(\Omega)$ of the Dirichlet Laplacian and the torsional rigidity $T(\Omega)$ of a bounded domain $\Omega\subset\R^n$. If $\Omega^\sharp$ is the ball with the same measure as $\Omega$, the Faber--Krahn and the Saint-Venant inequalities state that $\lambda_1(\Omega)\ge\lambda_1(\Omega^\sharp)$ and $T(\Omega)\le T(\Omega^\sharp)$. P\'olya and Szeg\H{o} conjectured that, among planar domains with prescribed torsional rigidity, the disk minimizes the first eigenvalue. The conjecture was proved by Kohler-Jobin \cite{KJ1,KJ2}, who showed that, if $B$ is the ball with $T(B)=T(\Omega)$, then
$$
\lambda_1(\Omega)\ \ge\ \lambda_1(B)\ \ge\ \lambda_1(\Omega^\sharp).
$$
Fixing the torsional rigidity rather than the volume therefore yields a sharper isoperimetric estimate, which contains both classical inequalities. In \cite{KJ}, following an idea of Bandle \cite{Bandle}, Kohler-Jobin introduced the \emph{generalized torsion problem} $-\Delta u=\alpha u+1$ in $\Omega$, $u=0$ on $\partial\Omega$, and the energy
\begin{equation}\label{KJ gen}
\mathcal K(\alpha,\Omega)=\max_{u\in H^1_0(\Omega)}\Big(-\int_\Omega|\nabla u|^2\,dx+\alpha\int_\Omega u^2\,dx+2\int_\Omega u\,dx\Big),\qquad\alpha<\lambda_1(\Omega),
\end{equation}
which interpolates between the torsion problem ($\alpha=0$) and the eigenvalue problem ($\alpha\to\lambda_1(\Omega)$). The key step is an \emph{isoperimetric monotonicity}: the radius $R(\alpha)$ of the ball having the same generalized torsion as $\Omega$ is a monotone function of $\alpha$. The method has been revisited for the $p$-Laplacian by Brasco \cite{Brasco} and for the fractional Laplacian in \cite{BdBFPV}.

For the Monge--Amp\`ere operator the isoperimetric behaviour is reversed. If $\Omega\subset\R^2$ is a bounded convex domain, the first eigenvalue $\sigma_1(\Omega)$ of the Monge--Amp\`ere operator, introduced by Lions \cite{L} and characterized variationally by Tso \cite{Tso1990}, is \emph{maximized} by ellipses among convex domains of given area (and minimized by triangles \cite{Gu}), while the Monge--Amp\`ere torsional rigidity is \emph{minimized} by ellipses \cite{BNT2009}. On the other hand, if the perimeter is prescribed, Talenti's symmetrization \cite{Tal81} (see also \cite{Tso1989}) gives the classical direction, with disks as optimal sets. Very recently, Della Pietra, Masiello, Nitsch, Salerno and Trombetti \cite{DMNST} proved the Kohler-Jobin inequality for the Monge--Amp\`ere operator in every dimension: at fixed torsional rigidity, ellipsoids maximize the Monge--Amp\`ere eigenvalue. Their method is dual to Kohler-Jobin's: an extremal function of the ball is transported along the torsion sublevel sets of $\Omega$ and then convexified, and no parameter $\alpha$ is involved.

The approach of the present paper originates in the Master theses \cite{TesiAla, TesiIntrabartolo}, discussed in July 2026, where the generalized torsional rigidity $Q(\alpha,\Omega)$ was introduced and the monotonicity of $R(\alpha)$ was proved for $\alpha$ in a neighbourhood $[0,\alpha_0]$ of $0$. The results of \cite{DMNST} and those of the present paper have been obtained independently and with different methods.

In this paper we follow Kohler-Jobin's original approach in the plane. For $\alpha<\sigma_1(\Omega)$ we consider the auxiliary problem
\begin{equation}\label{intro problem}
\Problem
\end{equation}
and the generalized torsional rigidity
\[
Q(\alpha,\Omega)=\max_{u\in\Phi_0(\Omega)}\Big(-\int_\Omega(-u)\det D^2u\,dx+\alpha\int_\Omega(-u)^3\,dx+3\int_\Omega(-u)\,dx\Big),
\]
where $\Phi_0(\Omega)$ is the cone of convex functions vanishing on $\partial\Omega$ (see Section \ref{sec:prelim}). We denote by $B_{R(\alpha)}$ the disk centered at the origin with $Q(\alpha,B_{R(\alpha)})=Q(\alpha,\Omega)$. Our main result reads as follows.

\begin{main}
Let $\Omega\subset\R^2$ be a bounded, uniformly convex domain with $C^\infty$ boundary. Then:
\begin{enumerate}
\item for every $\alpha<\sigma_1(\Omega)$ which is non-degenerate for $\Omega$ (in particular, for every $0 \le \alpha<\sigma_1(\Omega)$), the maximum defining $Q(\alpha,\Omega)$ is attained at the solution $U_\alpha$ of \eqref{intro problem}, and $Q(\alpha,\Omega)=2\int_\Omega(-U_\alpha)\,dx$;
\item the function $\alpha\mapsto R(\alpha)$ is nondecreasing on $[0,\sigma_1(\Omega))$, and $R(\alpha)\to R_\sigma$ as $\alpha\to\sigma_1(\Omega)$, where $B_{R_\sigma}$ is the disk with $\sigma_1(B_{R_\sigma})=\sigma_1(\Omega)$;
\item for every $\alpha\in[0,\sigma_1(\Omega))$,
\begin{equation}\label{bb}
\sigma_1(\Omega)\ \le\ \sigma_1(B_{R(\alpha)})\ \le\ \sigma_1(\Omega^\sharp);
\end{equation}
\item if $\Omega$ is not an ellipse, the second inequality in (3) is strict for every $\alpha\in[0,\sigma_1(\Omega))$, and the first one is strict for $\alpha=0$ (for every $\alpha\in[0,\sigma_1(\Omega))$ if $\partial\Omega$ is analytic).
\end{enumerate}
\end{main}

Here $\alpha$ is called non-degenerate for $\Omega$ if $1+\alpha U_\alpha^2>0$ in $\overline\Omega$ (Remark \ref{rem:degenerate}); every $\alpha\ge0$ is non-degenerate. For negative values of $\alpha$ the theorem is stated only in the non-degenerate regime, and the degenerate one is explicitly left out. Indeed, for $\alpha$ sufficiently negative the solution $U_\alpha$ always develops a flat bottom, namely a set of positive measure where $U_\alpha=-1/\sqrt{-\alpha}$ and $\det D^2U_\alpha=0$ (Example \ref{ex:dead core}). There $U_\alpha$ is neither strictly convex nor analytic, its distribution function jumps at the minimum, and the analyticity of $\partial\Omega$ no longer guarantees that $\delta$ changes sign finitely many times. What remains true for negative $\alpha$ is the following:
\begin{itemize}
\item item (1) holds for every $\alpha<0$ such that $U_\alpha\in\Phi_0(\Omega)$, that is $U_\alpha\in C^2(\Omega)\cap C^{1,1}(\overline\Omega)$, also in the presence of a flat bottom (Theorem \ref{thm:max});
\item if $\partial\Omega$ is analytic, items (2) and (3) hold on every interval $I\subset(-\infty,0]$ such that every $\beta\in I$ is non-degenerate both for $\Omega$ and for $B_{R(\beta)}$ (Theorem \ref{monotonia del raggio});
\item if $U_\alpha\in\Phi_0(\Omega)$ for $\alpha$ negative with $|\alpha|$ large, then $\sqrt{-\alpha}\,Q(\alpha,\Omega)\to2|\Omega|$ as $\alpha\to-\infty$ (Proposition \ref{prop:asymptotic}).
\end{itemize} 
For $\alpha=0$ the disk $B_{R(0)}$ has the same Monge--Amp\`ere torsional rigidity as $\Omega$, so that \eqref{bb} contains the Kohler-Jobin inequality of \cite{DMNST} in the plane; for $\alpha>0$, the radii $R(\alpha)$ increase towards $R_\sigma$, and the family of inequalities in \eqref{bb} interpolates between the reverse Faber--Krahn inequality $\sigma_1(\Omega)\le\sigma_1(\Omega^\sharp)$ of \cite{BNT2009} and the identity $\sigma_1(\Omega)=\sigma_1(B_{R_\sigma})$. In particular, since $R$ is nondecreasing, for $\alpha>0$ the upper bound $\sigma_1(B_{R(\alpha)})$ is smaller than the Kohler-Jobin bound $\sigma_1(B_{R(0)})$ (Corollary \ref{cor:chain}).

The monotonicity of $R(\alpha)$ has further consequences. The solutions $U_\alpha$ have larger $L^3$ and $L^\infty$ norms than the solutions in the disk with the same generalized torsional rigidity (Corollary \ref{cor:norms}); letting $\alpha\to\sigma_1(\Omega)$, we obtain reverse Chiti type inequalities for the Monge--Amp\`ere eigenfunctions (Corollary \ref{cor:eigenfunctions}, see also \cite{BT07}).

Let us describe the main difficulty. Differentiating the identity $Q(\alpha,\Omega)=Q(\alpha,B_{R(\alpha)})$, the sign of $R'(\alpha)$ turns out to be the sign of $\int_\Omega(-U_\alpha)^3\,dx-\int_{B_{R(\alpha)}}(-V_\alpha)^3\,dx$, where $V_\alpha$ is the solution on the disk. When $\alpha=0$, the restriction of $U_0$ to a sublevel set $\Omega_c=\{U_0<c\}$ solves, up to the additive constant $c$, the same torsion problem in $\Omega_c$, and the comparison follows from the reverse Saint-Venant inequality applied level by level. For $\alpha\neq0$ this invariance is lost: $U_\alpha-c$ solves in $\Omega_c$ the \emph{translated} problem $\det D^2Z=1+\alpha(Z+c)^2$. This is why the arguments of \cite{TesiAla, TesiIntrabartolo} only covered $\alpha$ in a neighbourhood of $0$. We overcome the obstruction in two steps. We first prove a reverse Saint-Venant inequality for the generalized torsion of the translated problem; in terms of the distribution functions $\mu_{U_\alpha}$, $\mu_{V_\alpha}$ and of $\delta=\mu_{U_\alpha}-\mu_{V_\alpha}$, it gives the family of weighted conditions
\[
\int_{L_\alpha}^c\delta(t)\,(1+\alpha ct)\,dt\ \ge0\qquad\text{at every level $c$ where }\delta(c)\ge0 .
\]
As a second step, we prove a one-dimensional lemma, a weighted and conditional version of Abel's summation formula, which turns these conditions into $\int_{L_\alpha}^0t^2\delta(t)\,dt\ge0$, that is $R'(\alpha)\ge0$. In this argument the analyticity of $\partial\Omega$ is used only to guarantee that $\delta$ changes sign finitely many times, and only in the non-degenerate regime, where $U_\alpha$ is analytic up to the boundary; for $\alpha\ge0$ this assumption is then removed by approximating $\Omega$ with domains having analytic boundary, since both the generalized torsional rigidity and the eigenvalue behave continuously under this approximation.

The paper is organized as follows. Section \ref{sec:prelim} collects preliminaries, a H\"older-type inequality for the Monge--Amp\`ere energy,  and the one-dimensional lemma. In Section \ref{sec:Q} we study $Q(\alpha,\Omega)$, prove item (1) and the asymptotic behaviour as $\alpha\to-\infty$. 
In Section \ref{4}, we focus on the case $\dom = B_R$. Section \ref{sec:translated} is devoted to the translated problem and to the weighted conditions above. The main results are proved in Section \ref{sec:main}, first for domains with analytic boundary and then, by approximation, under the standing assumptions; Section \ref{sec:main} also contains the equality cases and the consequences mentioned above. The Appendix contains the properties of the auxiliary functions used in the one-dimensional lemma.


\section{Notation and Preliminaries}\label{sec:prelim}

\subsection{Standing assumptions}\label{sec:standing}
Throughout the paper, unless otherwise stated, $\Omega$ is a bounded, open, uniformly convex subset of $\R^2$ with $C^\infty$ boundary; that is, $\partial\Omega$ is a $C^\infty$ curve whose curvature is bounded from below by a positive constant. We refer to these as the \emph{standing assumptions}. They are used for three purposes:
\begin{itemize}
\item they guarantee that the solutions of the Dirichlet problems for the Monge--Amp\`ere equation with smooth positive right-hand side belong to $C^\infty(\overline\Omega)$ \cite{CNS84}; in particular, this applies to the solution $U_\alpha$ of \eqref{Problem} whenever $\alpha$ is non-degenerate (see Remark \ref{rem:degenerate});
\item they are required by the desymmetrization procedure of \cite{BNT2009} (see Lemma \ref{lem:desym});
\item they allow the approximation of $\Omega$ by domains with analytic boundary (see Lemma \ref{lem:analytic approx}).
\end{itemize}
If $\alpha$ is non-degenerate, the sublevel sets $\{U_\alpha<c\}$, $c\in(\min U_\alpha,0]$, also satisfy the standing assumptions (see Section \ref{sec:translated}). The analyticity of $\partial\Omega$ is assumed only in Subsection \ref{sec:analytic}, and it is removed in Subsection \ref{sec:no analytic}. For general bounded convex domains we refer to the final remark of Section \ref{sec:main}.

\subsection{Rearrangements and properties}

We recall some definitions concerning the increasing rearrangement of a measurable function $u \colon \dom \to (-\infty, 0]$ (see, for instance, \cite{Tal76, kesavan2006symmetrization, Tro}).

The distribution function $\mu_u$ of $u$ is defined as the $2$-dimensional Lebesgue measure of its sublevel sets. Namely
\[
    \mu_u(t)= |\dom_t|\footnote{From now on, if $E \subset \R^2$ is a measurable set, we denote by $|E|$ the Lebesgue measure of $E$.}, \qquad t \leq 0,
\]
where $\dom_t= \{ x \in \Omega : u(x) < t \}$.
From the definition of $\mu_u$, it follows that $\mu_u$ is a left-continuous and nondecreasing function of $t$ and, if $u$ is smooth and $\nabla u\neq0$ on $\{u=t\}$, the following formula holds
\[
    \mu_u'(t)=\int_{u=t} \frac{1}{|\nabla u|} \, ds.
\]

The nondecreasing rearrangement $u^*$ of $u$ is defined as the generalized inverse function of $\mu_u$. Precisely
\[
    u^*(s) = \sup\{t \leq 0 : \mu_u(t) < s\}, \qquad s \in \left(0, |\dom|\right),
\]
while the spherically symmetric nondecreasing rearrangement $u^\sharp$ of $u$ is defined as
\[
    u^\sharp(x) = u^*(\pi |x|^2), \qquad x \in \dom^\sharp,
\]
where $\dom^\sharp$ is the disk, centered at the origin, having the same measure as $\dom$. This means that $u^\sharp$ is the only radially symmetric function, nondecreasing along the radii, whose level sets are disks (centered at the origin) with the same measure as the corresponding level sets of $u$.

From the above definitions, we immediately get  that $u$, $u^\ast$ and $u^\sharp$ are equidistributed, that is they share the same distribution function; therefore, it follows that
\begin{equation}\label{p-norm}
    \|u\|_{L^p(\Omega)} =\|u^\ast\|_{L^p(0,|\Omega|)}= \|u^\sharp \|_{L^p(\Omega^\sharp)}, \qquad p \geq 1 .
\end{equation}

\begin{remark}[Regularity of the distribution function]\label{rem:mu regular}
Let $u\in C^1(\overline\Omega)$ be a convex function, vanishing on $\partial\Omega$ and not identically zero; this is the case, in particular, for every $u\in\Phi_0(\Omega)$ (see Subsection \ref{sec:variational}). Let $m=\min_{\overline\Omega}u$ and let $x_0\in\Omega$ be a minimum point of $u$. Then $m<0$, $u<0$ in $\Omega$, and:
\begin{enumerate}
\item for every $t\in(m,0]$ the sublevel set $\Omega_t$ is a nonempty convex open set, and
\begin{equation}\label{gradient bound}
|\nabla u(x)|\ \ge\ \frac{u(x)-m}{\diam\Omega},\qquad x\in\overline\Omega ;
\end{equation}
in particular, $\nabla u\neq0$ on $\{u=t\}$ for every $t\in(m,0]$;
\item the function $t\mapsto\mu_u(t)^{1/2}$ is concave on $[m,0]$; $\mu_u$ is continuous and strictly increasing on $(m,0]$, and $\mu_u(t)\to|\{u=m\}|$ as $t\to m^+$;
\item if $u$ is Lipschitz continuous, then $\mu_u$ is Lipschitz continuous on $[m+\eps,0]$ for every $\eps>0$, and for a.e. $t\in(m,0)$
\[
0\ \le\ \mu_u'(t)=\int_{\{u=t\}}\frac{ds}{|\nabla u|}\ \le\ \frac{P(\Omega)\,\diam\Omega}{t-m};
\]
if moreover $u\in C^2(\Omega)$, then $\mu_u\in C^1((m,0))$ and the formula holds for every $t\in(m,0)$;
\item if $u\in C^2(\Omega)$ and $\det D^2u(x_0)>0$, then $\{u=m\}=\{x_0\}$, $\mu_u$ is continuous on $(-\infty,0]$ and strictly increasing on $[m,0]$, and
\[
\mu_u(t)=\frac{2\pi\,(t-m)}{\sqrt{\det D^2u(x_0)}}+o(t-m)\qquad\text{as }t\to m^+;
\]
\item $u^*$ is continuous and nondecreasing in $(0,|\Omega|)$, and $u^\sharp$ is convex.
\end{enumerate}
In particular, all the above properties hold for the solution $U_\alpha$ of \eqref{Problem} whenever $\alpha$ is non-degenerate (see Remark \ref{rem:degenerate}), since then $\det D^2U_\alpha=1+\alpha U_\alpha^2>0$ in $\overline\Omega$.
\end{remark}

Let us justify the claims of Remark \ref{rem:mu regular}. Since $u$ is convex and vanishes on $\partial\Omega$, we have $u\le0$, so that $m<0$. If $x\in\Omega\setminus\{x_0\}$, the half-line from $x_0$ through $x$ meets $\partial\Omega$ at a point $z$, and $x=(1-\theta)x_0+\theta z$ with $\theta\in(0,1)$; by convexity $u(x)\le(1-\theta)m<0$.

(1) The set $\Omega_t$ is convex, open and contains $x_0$. By convexity, $m=u(x_0)\ge u(x)+\nabla u(x)\cdot(x_0-x)$ for $x\in\Omega$, whence $|\nabla u(x)|\,|x-x_0|\ge u(x)-m$; the inequality extends to $\overline\Omega$ since $u\in C^1(\overline\Omega)$.

(2) For $t_1,t_2\in(m,0]$ and $\lambda\in[0,1]$, the convexity of $u$ gives $\lambda\Omega_{t_1}+(1-\lambda)\Omega_{t_2}\subseteq\Omega_{\lambda t_1+(1-\lambda)t_2}$, and the Brunn--Minkowski inequality \cite{burago2013geometric} yields
\[
\mu_u\big(\lambda t_1+(1-\lambda)t_2\big)^{1/2}\ \ge\ \lambda\,\mu_u(t_1)^{1/2}+(1-\lambda)\,\mu_u(t_2)^{1/2}.
\]
If $t_1=m$, then $\mu_u(t_1)=0$, and the same inequality follows from $x_0+(1-\lambda)(\Omega_{t_2}-x_0)\subseteq\Omega_{m+(1-\lambda)(t_2-m)}$. A concave function is continuous in the interior of its interval of definition, and $\mu_u$ is left-continuous at $0$. If $m<t_1<t_2\le0$, the set $\{t_1<u<t_2\}$ is open and, by the intermediate value theorem, nonempty, so that $\mu_u(t_1)<\mu_u(t_2)$. Finally $\bigcap_{t>m}\Omega_t=\{u=m\}$.

(3) By \eqref{gradient bound}, $\nabla u\neq0$ in $\{u>m\}$, so that the coarea formula \cite{evans1992measure} gives $\mu_u(t)=|\{u=m\}|+\int_m^t\int_{\{u=\tau\}}|\nabla u|^{-1}ds\,d\tau$ for $t\in(m,0]$. If $u\in C^2(\Omega)$, by the implicit function theorem the level set $\{u=t\}$, $t\in(m,0)$, is a $C^2$ closed curve depending continuously on $t$ in the $C^1$ topology, and the inner integral is continuous in $t$. On $\{u=t\}$ we have $|\nabla u|\ge(t-m)/\diam\Omega$, and the length of $\{u=t\}=\partial\Omega_t$ does not exceed $P(\Omega)$, by the monotonicity of the perimeter with respect to inclusion of convex sets.

(4) The set $\{u=m\}=\{u\le m\}$ is convex. If $\det D^2u(x_0)>0$, then $D^2u(x_0)$ is positive definite, $x_0$ is an isolated point of $\{u=m\}$, and therefore $\{u=m\}=\{x_0\}$. The asymptotic formula follows from the Taylor expansion $u(x)=m+\frac12D^2u(x_0)(x-x_0)\cdot(x-x_0)+o(|x-x_0|^2)$, by comparing $\Omega_t$ with the ellipses $\{\frac12D^2u(x_0)y\cdot y<(t-m)(1\pm\eps)\}$, whose area is $2\pi(t-m)(1\pm\eps)/\sqrt{\det D^2u(x_0)}$. Note that, without this assumption, $\{u=m\}$ may have positive measure, namely when $u$ is constant on an open set; then $\det D^2u=0$ there, and $\mu_u$ jumps at $t=m$.

(5) Let $s_0=|\{u=m\}|$. By (2), $u^*=m$ in $(0,s_0]$ and $u^*=\mu_u^{-1}$ in $(s_0,|\Omega|)$, which is continuous and strictly increasing. Moreover, $F=\mu_u^{1/2}$ is concave and increasing on $(m,0]$, so that $F^{-1}$ is convex and increasing; hence the function equal to $m$ on $[0,\sqrt{s_0}]$ and to $F^{-1}$ on $(\sqrt{s_0},|\Omega|^{1/2}]$ is convex and nondecreasing, and $u^\sharp(x)=u^*(\pi|x|^2)$ is its composition with the convex function $x\mapsto\sqrt\pi\,|x|$.

\medskip
If, more generally,  $u$ has convex level sets, we can define $\lambda_u(t)$ as the perimeter of the $t$-sublevel set of $u$. In particular, we denote by $P(\dom)$ the perimeter of $\dom$.
We define the rearrangement of $u$ with respect to the perimeters of its level sets as the function
\[
\tilde{u}(s) = \sup\{t \leq 0 : \lambda_u(t) < s\}, \qquad s \in \left(0, P(\dom)\right),
\]
that is the generalized inverse function of $\lambda_u$.

The spherical rearrangement $u^\bigstar$ of $u$ with respect to the perimeter of its level sets is defined as
\begin{equation*}
    u^\bigstar(x) = \tilde{u}(2\pi |x|), \qquad x \in \dom^\bigstar,
\end{equation*}
where $\dom^\bigstar$ is the disk, centered at the origin, having the same perimeter as $\dom$.

In contrast to the measure-preserving case, by the isoperimetric inequality, preserving the perimeter of the level sets only gives
\begin{equation}\label{p-norm1}
    \|u\|_{L^p(\Omega)} \le \|u^\bigstar\|_{L^p(\Omega^\bigstar)}, \qquad p \geq 1.
\end{equation}

\begin{remark}
We can show that $\lambda_u$ and $\tilde{u}$ satisfy properties analogous to those listed in Remark \ref{rem:mu regular} (see, for example, \cite{BrandoDiaz}, \cite{Tso1989}).
\end{remark}

Now we recall two fundamental inequalities, which we are going to refer to as P\'{o}lya--Szeg\H{o} principle and reverse P\'{o}lya--Szeg\H{o} principle. Related and profound arguments concerning these two inequalities can be found in \cite{Tal81, Tso1989} and \cite{BNT2009}, respectively.
\begin{proposition}[P\'{o}lya--Szeg\H{o} principle]
If $u \in C^2(\overline\dom)$ is a strictly convex function, vanishing on $\partial \dom$, then 
\begin{equation}
\label{PS MA}
    \int_\Omega (-u) \det D^2 u \, dx \ge \int_{\Omega^\bigstar} (-u^{\bigstar}) \det D^2 u^{\bigstar} \, dx.
\end{equation}
\end{proposition}
The reverse P\'olya--Szeg\H{o} principle is obtained in \cite{BNT2009} through a desymmetrization procedure, which we now recall. 
For a bounded convex set $L\subset\R^n$ containing the origin in its interior, we denote by
$L^\circ=\{\xi\in\R^n:\ \xi\cdot y\le1\ \text{for every }y\in L\}$ its polar set. The Santal\'o point of $L$ is the unique point $s\in L$ minimizing $z\mapsto|(L-z)^\circ|$ in $L$. The following lemma is stated in \cite{BNT2009} in $\R^n$; we shall use it with $n=2$.

\begin{lemma}[{\cite[Lemma 3.1]{BNT2009}}]\label{lem:desym}
Let $K,L\subset\R^n$ be two $C^2$ bounded, convex, open sets with the same measure and let $w\in C^2(K)$ be a convex function, vanishing on $\partial K$. Then there exists a function $w_L$ satisfying the following properties:
\begin{enumerate}
\item $w_L $ is a convex function of class $C^2(L\setminus\{s\})$, vanishing on $\partial L$;
\item $w_L$ is equidistributed with $w$;
\item $w_L$ has level sets homothetic to $L$, all of them having the same Santal\'o point.
\end{enumerate}
\end{lemma}
The function $w_L$ is constructed by prescribing its sublevel sets: for every $t\in(\min_K w,0]$, the set $\{w_L<t\}$ is the homothetic copy of $L$, with respect to the Santal\'o point $s$ of $L$, having the same measure as $\{w<t\}$. Hence $w$ and $w_L$ are equidistributed by construction, and the convexity of $w_L$ follows from the Brunn--Minkowski inequality, which gives the concavity of $t\mapsto\mu_w(t)^{1/n}$ (see item (2) of Remark \ref{rem:mu regular} for $n=2$). 
\begin{proposition}[{\cite[Theorem 3.1]{BNT2009}}]\label{prop:RPS}
Let $\Omega$ satisfy the standing assumptions and let $\mathcal E(\Omega)$ be an ellipse having the same measure as $\Omega$. Let $w\in C^2(\mathcal E(\Omega))$ be a negative convex function having elliptical symmetry\footnote{That is, its sublevel sets are ellipses concentric and homothetic to $\mathcal E(\Omega)$.} and vanishing on the boundary, and let $w_\Omega$ be the function given in Lemma \ref{lem:desym} (with the choice $K=\mathcal E(\Omega)$ and $L=\Omega$). Then
\begin{equation}
\label{RPS MA}
    \int_{\Omega} (-w_{\Omega})  \det D^2w_{\Omega} \, dx \le  \int_{\mathcal{E}(\Omega)} (-w)  \det D^2w \, dx,
\end{equation}
equality holding if and only if $\Omega$ is an ellipse. 
\end{proposition}

Inequality \eqref{RPS MA} is obtained in \cite{BNT2009} by writing the Monge--Amp\`ere energy of $w_\Omega$ on each level set in terms of the area of the polar set of $\Omega-s$, and then applying the Blaschke--Santal\'o inequality $|\Omega|\,|(\Omega-s)^\circ|\le\pi^2$, with equality only for ellipses.

\begin{remark}
We need to use the desymmetrized function built in Lemma \ref{lem:desym} as a trial function in the variational characterizations \eqref{var sigma}--\eqref{var tor} below. In general, however, $w_\Omega$ is not twice differentiable at the Santal\'o point (it is twice differentiable there only if $\Omega$ is an ellipse centered at $s$, whenever $\det D^2w>0$ at the minimum point of $w$), so that $w_\Omega\notin\Phi_0(\Omega)$. Since the lack of regularity is confined to the point $s$, it is enough to proceed by approximation, as stated in the following lemma.
\end{remark}

\begin{lemma}\label{lem:approx desym}
Let $w$ and $w_\Omega$ be as in Proposition \ref{prop:RPS}, and assume moreover that $w\in C^2(\overline{\mathcal E(\Omega)})$. Then there exists a sequence $\{w_k\}\subset\Phi_0(\Omega)$ such that $w_k\to w_\Omega$ uniformly in $\overline\Omega$, $\sup_k\|D^2w_k\|_{L^\infty(\Omega)}<+\infty$, and $D^2w_k\to D^2w_\Omega$ in $\overline\Omega\setminus\{s\}$. In particular,
\[
\int_\Omega(-w_k)\det D^2w_k\,dx\to\int_\Omega(-w_\Omega)\det D^2w_\Omega\,dx,\qquad \int_\Omega F(w_k)\,dx\to\int_\Omega F(w_\Omega)\,dx
\]
for every continuous function $F$.
\end{lemma}
\begin{proof}
Since $w$ has elliptical symmetry, $w(y)=\varphi\big(\rho_{\mathcal E(\Omega)-y_0}(y-y_0)\big)$, where $y_0$ is the center of $\mathcal E(\Omega)$, $\rho_K(z)=\inf\{r>0:\ z\in rK\}$ denotes the gauge function of a convex set $K$ containing the origin, and $\varphi\in C^2([0,1])$ is convex and nondecreasing, with $\varphi'(0)=0$, so that $0\le\varphi'(r)\le\|\varphi''\|_\infty r$. Since the sublevel sets of $w_\Omega$ are homothetic to $\Omega$ with respect to $s$, and have the same measure as those of $w$, we have $w_\Omega(x)=\varphi(\rho(x-s))$, with $\rho=\rho_{\Omega-s}$. The gauge $\rho$ is smooth in $\R^2\setminus\{0\}$, and $\nabla\rho$, $D^2\rho$ are homogeneous of degree $0$ and $-1$; hence, from $D^2w_\Omega=\varphi''(\rho)\nabla\rho\otimes\nabla\rho+\varphi'(\rho)D^2\rho$, we get $w_\Omega\in C^{1,1}(\overline\Omega)\cap C^2(\overline\Omega\setminus\{s\})$.

For $k\ge1$ let $\chi_k\in C^1([0,\infty))$ be nondecreasing, with $\chi_k(r)=kr$ in $[0,\frac1{2k}]$, $\chi_k=1$ in $[\frac2k,\infty)$ and $0\le\chi_k'\le k$, and set
\[
\varphi_k(r)=-\int_r^1\varphi'(\tau)\,\chi_k(\tau)\,d\tau,\qquad w_k(x)=\varphi_k\big(\rho(x-s)\big).
\]
Since $\varphi_k'=\varphi'\chi_k$ is nonnegative and nondecreasing, $w_k$ is convex; moreover $w_k=0$ on $\partial\Omega$, $w_k=w_\Omega$ where $\rho(x-s)\ge2/k$, and $|w_k-w_\Omega|\le\int_0^{2/k}\varphi'\to0$. Since $\varphi_k'(r)\le\|\varphi''\|_\infty kr^2$ and $|\varphi_k''(r)|\le2\|\varphi''\|_\infty kr$ for $r\le\frac1{2k}$, we have $D^2w_k(x)\to0$ as $x\to s$, so that $w_k\in\Phi_0(\Omega)$; finally $|\varphi_k''|\le3\|\varphi''\|_\infty$ gives $\sup_k\|D^2w_k\|_\infty<+\infty$, and the convergence of the integrals follows by using the dominated convergence theorem.
\end{proof}

\medskip
\subsection{Eigenvalue and torsional rigidity: variational characterization}\label{sec:variational}
Now, we recall the definition of the Monge--Amp\`ere eigenvalue (see, for instance, \cite{L}, \cite{Tso1990}, \cite{W}). There exists a positive constant $\sigma_1(\dom)$, which depends only on $\dom$, such that:
\begin{enumerate}
    \item there exists a negative function $\psi_1 \in C^{\infty}(\Omega) \cap C^{1,1}(\overline{\Omega})$ that solves
    \[
        \begin{cases}
            \det D^2 \psi_1 = \sigma_1(\dom) \psi_1^2 & \text{in } \dom \\
            \psi_1 = 0 & \text{on } \partial \dom \\
            \psi_1 \text{ convex } & \text{in } \dom;
        \end{cases}
    \]
    \item $\sigma_1(\dom)$ is simple, i.e. $\psi_1$ is unique up to a positive multiplicative constant;
    \item $\sigma_1(\dom)$ is decreasing with respect to domain inclusion, i.e. if $\dom_1 \subset \dom_2$, then $\sigma_1(\dom_1) \ge \sigma_1(\dom_2)$.
\end{enumerate}
The validity of the above properties motivates why $\sigma_1(\dom)$ is known as the eigenvalue of the Monge--Amp\`ere operator. Moreover, $\sigma_1(\dom)$ can be variationally characterized as follows. Let
\[
    \Phi_0(\Omega) = \{u \, \in C^2(\Omega) \cap C^{1,1}(\overline{\Omega}) : u \text{ convex in } \Omega,\, u \text{ nonzero,} \, u=0 \text{ on } \partial \Omega \}
\]
be the cone of convex $C^2$ functions, with Lipschitz continuous gradient up to the boundary, negative in $\Omega$ and vanishing on the boundary; then
\begin{equation}\label{var sigma}
    \sigma_1(\Omega) =  \min \left\{ \frac{\displaystyle\int_{\Omega} (-u) \det D^2u \, dx}{\displaystyle\int_{\Omega} (-u)^3 \, dx} : u \in \Phi_0(\Omega) \right\},
\end{equation}
the minimum being attained at $\psi_1$ (see \cite{Tso1990} and \cite[(2.8)]{BNT2009}).
From \eqref{p-norm}--\eqref{RPS MA} and Lemma \ref{lem:approx desym}, we immediately obtain the Faber--Krahn inequality
\begin{equation}
\label{FK MA}
    \sigma_1(\Omega) \ge \sigma_1(\Omega^\bigstar),
\end{equation}
and the reverse Faber--Krahn-type inequality
\begin{equation}
\label{RFS MA}
    \sigma_1(\Omega) \,\le \, \sigma_1(\Omega^\sharp).
\end{equation}

\noindent
In addition to the eigenvalue, we introduce another variational quantity, the so-called torsional rigidity $T(\dom)$ (see \cite{BNT2009}), defined as
\begin{equation}\label{var tor}
    \frac{1}{T(\Omega)} = \min \left\{ \frac{\displaystyle \int_{\Omega}\,(-\varphi) \det D^2\varphi\, dx}{\displaystyle \left(\int_{\Omega} (-\varphi) \, dx \right)^3} : \varphi \in \Phi_0(\Omega) \right\} = \frac{1}{\displaystyle\left(\int_{\Omega}  (-u)\,dx\right)^2},
\end{equation}
where $u$ is the unique solution to the problem
\[
    \begin{cases}
        \det\, D^2u = 1  & \text{in }\Omega \\
         u=0 & \text{on } \partial \Omega \\
        u \text{ convex} & \text{in } \Omega.
    \end{cases}
\]
With the same arguments used above, that are \eqref{p-norm}--\eqref{RPS MA} and Lemma \ref{lem:approx desym}, we get the following inequalities
$$
    T(\Omega) \le T(\Omega^{\bigstar}), \qquad 
    T(\Omega) \ge T(\Omega^{\sharp}).
$$

\begin{remark}
    Let $B_R$ be the disk in $\mathbb{R}^2$, centered at the origin, with radius $R>0$. Then, with a change of variables, the following scaling rule holds
    \[
    \sigma_1(B_R) = \frac{\sigma_1(B_1)}{R^4}, \qquad T(B_R)=R^8\,T(B_1).
    \]
\end{remark}

\subsection{An auxiliary problem}
Following the same approach used for the Dirichlet Laplacian in \cite{KJ}, we consider the auxiliary problem
\begin{equation} \label{Problem}
    \begin{cases}
    \det D^2 u = \big(1+\alpha u^2\big)_+ & \text{in } \dom \\
    u = 0 & \text{on } \partial \dom \\
    u \text{ convex } & \text{in } \dom,
\end{cases}
\end{equation}
where $\alpha < \autov$. For $\alpha\ge0$ the positive part is irrelevant. The associated energy functional is
\begin{equation} \label{Q(a,O)}
    Q_{\Omega}(u; \alpha) = -\int_{\Omega}(-u )\det D^2 u \,dx + \alpha \int_{\Omega} (-u)^3\,dx + 3\int_{\Omega} (-u)\,dx,
\end{equation}
for every $u \in \Phi_0(\dom)$.

Problem \eqref{Problem} admits a unique solution $U_\alpha$ for every $\alpha < \autov$. We distinguish two cases:
\begin{enumerate}
    \item Case $\alpha \ge 0$: existence and uniqueness follow from \cite{Tso1990} (see also \cite{L});
    \item Case $\alpha < 0$: the function $f(u)=(1+\alpha u^2)_+$ is nondecreasing for $u\le0$. Since the torsion function $U_0$ satisfies $\det D^2U_0=1\ge f(U_0)$ and $0$ satisfies $\det D^20=0\le f(0)$, existence follows by monotone iteration between the subsolution $U_0$ and the supersolution $0$, and uniqueness follows from the comparison principle for Monge--Amp\`ere equations with nondecreasing right-hand side.
\end{enumerate}
We explicitly note that for $\alpha<0$ we obtain, directly from the equation, an a priori bound for the $L^\infty$-norm of the solution $U_\alpha$, that is
\begin{equation}
\label{stima L^inf Ualpha}
    \|U_\alpha\|_{L^\infty(\dom)} \le \frac{1}{\sqrt{-\alpha}}.
\end{equation}
In particular, $\det D^2U_\alpha=1+\alpha U_\alpha^2$ for every $\alpha<\sigma_1(\Omega)$.

\begin{remark}[The degenerate case]\label{rem:degenerate}
If $\alpha\ge0$, or if $\alpha<0$ and $1+\alpha U_\alpha^2>0$ in $\overline\Omega$, then the right-hand side of \eqref{Problem} is smooth and positive, and $U_\alpha\in C^\infty(\overline\Omega)$ by \cite{CNS84,TW08b} and a bootstrap argument. We say that $\alpha$ is \emph{non-degenerate} for $\Omega$ if this is the case; every $\alpha\ge0$ is non-degenerate, and so is every $\alpha<0$ close to $0$ (see Example \ref{ex:dead core} for a quantitative statement). For $\alpha$ very negative, $U_\alpha$ may reach the value $-1/\sqrt{-\alpha}$ and develop a flat region where $\det D^2U_\alpha=0$. In Section \ref{sec:Q} we only use that $U_\alpha\in\Phi_0(\Omega)$; in Sections \ref{sec:translated} and \ref{sec:main}, where we need strict convexity and analyticity of $U_\alpha$ and of the solution on the comparison disk, we assume non-degeneracy explicitly.
\end{remark}

\begin{figure}[ht]
\centering
\includegraphics[width=0.7\textwidth]{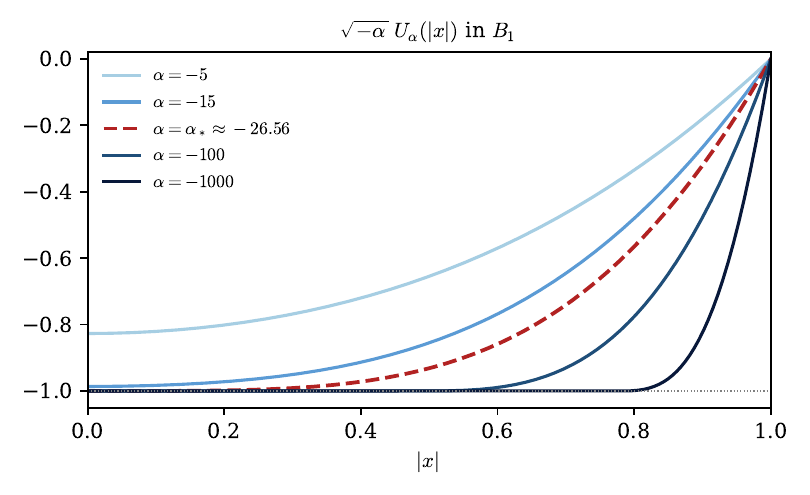}
\caption{The rescaled radial profiles $\sqrt{-\alpha}\,U_\alpha(|x|)$ of the solutions of \eqref{Problem} in the unit disk for several negative values of $\alpha$. For $\alpha<\alpha_*\approx-26.556$ the solution is constant, equal to $-1/\sqrt{-\alpha}$, in a disk centered at the origin.}
\label{fig:deadcore}
\end{figure}

\begin{example}[Flat zones in the disk]\label{ex:dead core}
If $w$ is a convex solution of $\det D^2w=(1-w^2)_+$ in $B_S$, $w=0$ on $\partial B_S$, then $U(x)=(-\alpha)^{-1/2}w((-\alpha)^{1/4}\ x)$ solves \eqref{Problem} in $B_R$, with $R=S\,(-\alpha)^{-1/4}$. Hence $U_\alpha$ has a flat zone in $B_R$ if and only if the solution $w$ in $B_S$, $S=R\,(-\alpha)^{1/4}$, attains the value $-1$ on a set of positive measure. For radial functions $w=w(r)$ the equation reads
\[
\frac{w''\,w'}{r}=(1-w^2)_+,\qquad\text{that is}\qquad \big((w')^2\big)'=2r\,(1-w^2)_+,\qquad w'(0)=0 .
\]
Since $1-w^2=2(w+1)+o(w+1)$ as $w\to-1$, the right-hand side vanishes only linearly at the level $-1$, while the Monge--Amp\`ere operator is homogeneous of degree $2$; this allows solutions which are identically $-1$ on a disk. Precisely, there are three types of radial solutions:
\begin{itemize}
\item for $m\in(-1,0)$, the solution with $w(0)=m$, $w(r)=m+\frac12\sqrt{1-m^2}\,r^2+o(r^2)$, which has no flat zone;
\item the threshold solution $w(r)=-1+\frac{r^4}{24}+o(r^4)$, which attains $-1$ only at the origin;
\item for $\rho>0$, the solution with a flat zone, $w\equiv-1$ in $[0,\rho]$ and $w(r)=-1+\frac{\rho}{9}(r-\rho)^3+\frac1{21}(r-\rho)^4+o((r-\rho)^4)$ for $r>\rho$.
\end{itemize}
In each case $w$ is convex and increasing as long as $w\le0$, and we denote by $S$ the radius where it vanishes. Integrating the equation numerically, we find that the radius $S$ increases from $0$ to $S_*\approx2.27008$ as $m$ decreases from $0$ to $-1$, that $S=S_*$ for the threshold solution, and that $S$ increases from $S_*$ to $+\infty$ as $\rho$ increases from $0$ to $+\infty$. By the uniqueness of the solution to \eqref{Problem} for $\alpha<0$, these are all the solutions. Consequently, in the unit disk $B_1$:
\begin{itemize}
\item every $\alpha\in(\alpha_*,0]$, with $\alpha_*=-S_*^4\approx-26.556$, is non-degenerate;
\item for $\alpha=\alpha_*$, $U_\alpha$ attains the value $-1/\sqrt{-\alpha}$ only at the origin, so that $\alpha_*$ is degenerate;
\item for $\alpha<\alpha_*$, $U_\alpha\equiv-1/\sqrt{-\alpha}$ in a disk $B_{\rho(\alpha)}$, with, for instance, $\rho(-100)\approx0.477$ and $\rho(-1000)\approx0.775$ (see Figure \ref{fig:deadcore}).
\end{itemize}
Since $w+1=o((r-\rho)^2)$ near the flat zone, in this example $U_\alpha\in C^2(\overline{B_1})$, so that $U_\alpha\in\Phi_0(B_1)$ and Theorem \ref{thm:max} applies; however, $\det D^2U_\alpha=0$ in $B_{\rho(\alpha)}$, and the strict convexity used in Sections \ref{sec:translated} and \ref{sec:main} fails.

The disk also gives a quantitative version of the non-degeneracy for general domains. Let $\Omega$ satisfy the standing assumptions and let $B_r(x_0)\subseteq\Omega\subseteq B_R(y_0)$. By the comparison principle, as in the proof of item (1) of Lemma \ref{positivita e crescenza rispetto a Omega di Q(a,Omega)}, the solutions of \eqref{Problem} in $B_r(x_0)$, $\Omega$ and $B_R(y_0)$ are ordered in the reverse order of the domains. Since all of them are bounded from below by $-1/\sqrt{-\alpha}$, we obtain: every $\alpha\in\big(-(S_*/R)^4,0\big]$ is non-degenerate for $\Omega$, while for every $\alpha<-(S_*/r)^4$ the solution $U_\alpha$ has a flat zone, which contains a disk centered at $x_0$.
\end{example}

\subsection{Some supplementary lemmata}
For $u\in C^2(\Omega)$, let us denote by $A(u)=\operatorname{cof}(D^2u)$ the cofactor matrix of $D^2u$; if $u$ is convex, $A(u)$ is symmetric and positive semidefinite. Since the rows of $A(v)$ are divergence free, $\tr(A(v)D^2w)=\divergence(A(v)\nabla w)$, and $\tr(A(u)D^2u)=2\det D^2u$. For functions in $C^2(\Omega)\cap C^{1,1}(\overline\Omega)$ vanishing on $\partial\Omega$, the integrations by parts below are performed on $\{x\in\Omega:\ \dist(x,\partial\Omega)>\eta\}$, and then one lets $\eta\to0^+$, the vector fields involved being bounded.

\begin{remark}\label{rem:symmetry}
    By integration by parts, for any $u,v \in \Phi_0(\dom)$, it holds
    \[
        \int_\dom A(u)\nabla u \cdot \nabla v \,dx = 2\int_\dom (-v)\det D^2u\,dx = \int_\dom A(v) \nabla u \cdot \nabla u \, dx
    \]
(see, for example, \cite{BT07}).    More generally, the trilinear form $B(u,v,w)=\int_\dom(-u)\tr(A(v)D^2w)\,dx$, defined for functions in $C^2(\Omega)\cap C^{1,1}(\overline\Omega)$ vanishing on $\partial\Omega$, is invariant under permutations of its arguments, and $B(w,w,z)=\int_\dom A(z)\nabla w\cdot\nabla w\,dx\ge0$ whenever $z$ is convex.
\end{remark}

We now establish the following inequality, which can be interpreted as a H\"older-type inequality involving the Hessian energy.
\begin{lemma}\label{lem:CS per D^2u}
Let $u, v \in \Phi_0(\dom)$. Then
\[
    \int_\dom (-v)\det D^2 u\,dx \le \left(\int_\dom (-u)\det D^2 u\,dx\right)^{\frac{2}{3}}\left(\int_\dom (-v)\det D^2 v\,dx\right)^{\frac{1}{3}}.
\]
\end{lemma}

\begin{proof}
If $\int_\dom(-v)\det D^2u\,dx=0$ there is nothing to prove, so we assume it is positive. For a convex $u\in\Phi_0(\Omega)$, the bilinear form
\[
    a_u(\varphi,\psi) = \int_\Omega A(u)\nabla \varphi \cdot \nabla \psi \, dx
\]
is symmetric and positive semidefinite, since $A(u)$ is. Applying the Cauchy--Schwarz inequality to $a_u(u,v)$ yields
\[
    a_u(u,v) \le a_u(u,u)^{\frac{1}{2}}\, a_u(v,v)^{\frac{1}{2}},
\]
that is, by Remark \ref{rem:symmetry},
\begin{align*}
    \int_\Omega A(u)\nabla u \cdot \nabla v \, dx
    &\le \left(\int_\Omega A(u)\nabla u \cdot \nabla u \, dx \right)^{\frac{1}{2}}\left(\int_\Omega A(u)\nabla v \cdot \nabla v \, dx\right)^{\frac{1}{2}} \\
    &= \left(\int_\Omega A(u)\nabla u \cdot \nabla u \, dx\right)^{\frac{1}{2}}\left(\int_\Omega A(v)\nabla u \cdot \nabla v \, dx\right)^{\frac{1}{2}}.
\end{align*}
Applying the Cauchy--Schwarz inequality to $a_v(u,v)$ gives
\begin{align*}
    \int_\Omega A(v)\nabla u \cdot \nabla v \,dx
    &\le \left(\int_\Omega A(v)\nabla u \cdot \nabla u \,dx\right)^{\frac{1}{2}}\left(\int_\Omega A(v)\nabla v \cdot \nabla v \,dx\right)^{\frac{1}{2}}\\
    &= \left(\int_\Omega A(u)\nabla u \cdot \nabla v \,dx\right)^{\frac{1}{2}}\left(\int_\Omega A(v)\nabla v \cdot \nabla v \,dx\right)^{\frac{1}{2}},
\end{align*}
where we used Remark \ref{rem:symmetry} again. Substituting this estimate into the preceding inequality, we obtain
\[
    \int_\Omega A(u)\nabla u \cdot \nabla v \,dx
    \le \left(\int_\Omega A(u)\nabla u \cdot \nabla u \,dx\right)^{\frac{1}{2}}\left(\int_\Omega A(u)\nabla u \cdot \nabla v \,dx\right)^{\frac{1}{4}}\left(\int_\Omega A(v)\nabla v \cdot \nabla v \,dx\right)^{\frac{1}{4}}.
\]
Dividing by the positive quantity $\left(\int_\Omega A(u)\nabla u \cdot \nabla v\,dx\right)^{1/4}$ and rearranging the powers yields
\[
    \int_\Omega A(u)\nabla u \cdot \nabla v \,dx
    \le \left(\int_\Omega A(u)\nabla u \cdot \nabla u \,dx\right)^{\frac{2}{3}}\left(\int_\Omega A(v)\nabla v \cdot \nabla v\,dx\right)^{\frac{1}{3}},
\]
which, by Remark \ref{rem:symmetry}, is the claim.
\end{proof}

The next lemma will be used both for problem \eqref{Problem} and for the translated problem of Section \ref{sec:translated}. 
\begin{lemma}\label{lem:boundary}
Let $G\subset\R^2$ be a bounded convex domain and let $v$ be a convex function in $G$, continuous in $\overline G$, with $v\le0$ on $\partial G$ and $m=\min_{\overline G}v<0$. Then
\[
    -v(x)\ \ge\ \frac{|m|}{\diam G}\,\dist(x,\partial G),\qquad x\in G.
\]
If moreover $v=0$ on $\partial G$ and $v$ is Lipschitz continuous in $\overline G$ with constant $L_v$, then $-v(x)\le L_v\,\dist(x,\partial G)$.
\end{lemma}

\begin{proof}
Let $x_0\in G$ be a minimum point of $v$ and let $x\in G\setminus\{x_0\}$. Let $z\in\partial G$ be the point where the half-line from $x_0$ through $x$ intersects $\partial G$, and write $x=(1-\lambda)x_0+\lambda z$ with $\lambda=|x-x_0|/|z-x_0|\in(0,1)$. By convexity,
\[
v(x)\le(1-\lambda)v(x_0)+\lambda v(z)\le(1-\lambda)\,m,
\]
so that $-v(x)\ge(1-\lambda)|m|=\frac{|x-z|}{|z-x_0|}|m|\ge\frac{\dist(x,\partial G)}{\diam G}|m|$. The second inequality follows by choosing $y\in\partial G$ with $|x-y|=\dist(x,\partial G)$.
\end{proof}
We conclude this section with a one-dimensional lemma, which will play a fundamental role in the proof of the main result of this paper. For $\alpha\in\R$ and $c,t\le0$ we set
\[
w_c(t)=1+\alpha ct.
\]

\begin{lemma} \label{lemmino}
Let $\alpha\in\R$ and $L<0$, with $1+\alpha L^2>0$ if $\alpha<0$, so that $w_c(t)>0$ for every $c,t\in[L,0]$. Let $\delta\in C([L,0])$ be such that
\[
\int_L^0\delta(t)\,dt=0,
\]
and assume that there are points $L=a_N<a_{N-1}<\dots<a_1<a_0=0$ such that $\delta$ has constant sign on each interval $[a_j,a_{j-1}]$, the signs being alternate. Set
\[
T(c)=\int_L^c\delta(t)\,w_c(t)\,dt .
\]
If $T(a_j)\ge0$ for every $j\in\{1,\dots,N-1\}$ such that $\delta\ge0$ in $[a_j,a_{j-1}]$, then
\[
\int_L^0 \delta(t)\,t^2\,dt \ge 0.
\]
\end{lemma}

\begin{proof}
Note that $T(0)=\int_L^0\delta(t)\,dt=0$. If $N=1$, then $\delta$ has constant sign and zero mean, so $\delta\equiv0$. Let $N\ge2$.

\smallskip
\noindent\emph{Step 1: reduction.} Assume that $\delta\le0$ in $[L,a_{N-1}]$. Then $\delta\ge0$ in $[a_{N-1},a_{N-2}]$, so that $T(a_{N-1})\ge0$; since $w_{a_{N-1}}>0$ and $\delta\le0$ in $[L,a_{N-1}]$, we get $\delta\equiv0$ in $[L,a_{N-1}]$. Hence $\delta\ge0$ in $[L,a_{N-2}]$, and we can remove the point $a_{N-1}$ from the partition; the hypotheses still hold for the remaining points. Iterating, we may assume that $\delta\ge0$ in $[L,a_{N-1}]$, and that $N\ge2$ (otherwise $\delta\equiv0$).

\smallskip
\noindent\emph{Step 2: the top interval.} If $\delta\le0$ in $[a_1,0]$ we set $P=0$ and $c_j=a_j$ for $j=0,\dots,N$. If $\delta\ge0$ in $[a_1,0]$, then $\int_{a_1}^0\delta(t)\,t^2\,dt\ge0$, $T(a_1)\ge0$ by assumption, and we set $P=a_1$ and $c_j=a_{j+1}$ for $j=0,\dots,N-1$. In both cases $T(P)\ge0$, $\int_L^0\delta(t)\,t^2\,dt\ge\int_L^P\delta(t)\,t^2\,dt$, and there is $m\ge1$ such that $P=c_0>c_1>\dots>c_{2m}=L$ with
\begin{itemize}
    \item $\delta\le0$ in $[c_{2k-1},c_{2k-2}]$ and $\delta\ge0$ in $[c_{2k},c_{2k-1}]$, $k=1,\dots,m$;
    \item $T(c_{2k-2}) \ge0$, $k=1,\dots,m$.
\end{itemize}
It suffices to prove that $\int_L^P\delta(t)\,t^2\,dt\ge0$.

\smallskip
\noindent\emph{Step 3: the induction.} Set $A_0\equiv0$ and, for $k=1,\dots,m$,
\[
g_k(t)=\frac{t^2-A_{k-1}(t)}{w_{c_{2k-2}}(t)},\qquad A_k(t)=A_{k-1}(t)+g_k(c_{2k-1})\,w_{c_{2k-2}}(t).
\]
By Lemma \ref{lem:gk} in the Appendix, $g_k$ is nonnegative and nonincreasing in $[L,c_{2k-3}]$ (with $c_{-1}:=P$); in particular
\begin{equation}\label{t2 ge Ak}
t^2\ge A_k(t)\qquad\text{for every }t\in[L,c_{2k-1}],
\end{equation}
since $g_k(t)\ge g_k(c_{2k-1})$ there. We claim that, for $k=1,\dots,m$,
\begin{equation}\label{claim k}
\int_L^P\delta(t)\,t^2\,dt\ \ge\ \int_L^{c_{2k-1}}\delta(t)\big(t^2-A_k(t)\big)\,dt .
\end{equation}
We proceed by induction. For $k=1$: in $[c_1,P]$ we have $\delta\le0$ and, since $g_1$ is nonincreasing, $t^2=g_1(t)w_P(t)\le g_1(c_1)w_P(t)$. Hence
\begin{align*}
\int_{c_1}^P\delta(t)\,t^2\,dt&\ge g_1(c_1)\int_{c_1}^P\delta(t)\,w_P(t)\,dt
= g_1(c_1)\Big[T(P)-\int_L^{c_1}\delta(t)\,w_P(t)\,dt\Big]\\
&\ge -g_1(c_1)\int_L^{c_1}\delta(t)\,w_P(t)\,dt,
\end{align*}
which gives \eqref{claim k} for $k=1$, since $A_1=g_1(c_1)w_P$. Assume that \eqref{claim k} holds for some $k\le m-1$. Since $\delta\ge0$ in $[c_{2k},c_{2k-1}]$, by \eqref{t2 ge Ak},
\[
\int_L^{c_{2k-1}}\delta(t)\big(t^2-A_k\big)\,dt\ \ge\ \int_L^{c_{2k+1}}\delta(t)\big(t^2-A_k\big)\,dt+\int_{c_{2k+1}}^{c_{2k}}\delta(t)\big(t^2-A_k\big)\,dt .
\]
In $[c_{2k+1},c_{2k}]$ we have $\delta\le0$ and $t^2-A_k(t)=g_{k+1}(t)\,w_{c_{2k}}(t)\le g_{k+1}(c_{2k+1})\,w_{c_{2k}}(t)$, hence
\begin{align*}
\int_{c_{2k+1}}^{c_{2k}}\delta(t)\big(t^2-A_k\big)\,dt
&\ge g_{k+1}(c_{2k+1})\Big[T(c_{2k})-\int_L^{c_{2k+1}}\delta(t)\,w_{c_{2k}}(t)\,dt\Big]\\
&\ge -g_{k+1}(c_{2k+1})\int_L^{c_{2k+1}}\delta(t)\,w_{c_{2k}}(t)\,dt .
\end{align*}
Putting together the last two inequalities we obtain \eqref{claim k} with $k+1$ in place of $k$.

\smallskip
\noindent\emph{Step 4: conclusion.} By \eqref{claim k} with $k=m$, since $\delta\ge0$ in $[L,c_{2m-1}]$ and \eqref{t2 ge Ak} holds,
\[
\int_L^P\delta(t)\,t^2\,dt\ \ge\ \int_L^{c_{2m-1}}\delta(t)\big(t^2-A_m(t)\big)\,dt\ \ge0 .
\]
\end{proof}

\begin{remark}
The proof uses neither the continuity nor the analyticity of $\delta$, but only the finiteness of its sign changes and the sign conditions at the points $a_j$. For $\alpha=0$, Lemma \ref{lemmino} is a continuous version of Abel's summation formula. Indeed, setting
\[
F(c)=\int_L^c\delta(t)\,dt,\qquad c\in[L,0],
\]
we have $F(L)=F(0)=0$ and, integrating by parts,
\[
\int_L^0\delta(t)\,t^2\,dt=\big[F(t)\,t^2\big]_L^0-2\int_L^0 t\,F(t)\,dt=2\int_L^0|t|\,F(t)\,dt .
\]
Since $w_c\equiv1$, the assumption of the lemma reads $F(a_j)\ge0$ at every left endpoint $a_j$ of an interval where $\delta\ge0$. As $F$ is nondecreasing on the intervals where $\delta\ge0$ and nonincreasing on those where $\delta\le0$, its minimum on $[L,0]$ is attained either at one of these points or at $L$ or $0$; hence $F\ge0$ in $[L,0]$, and the claim follows. When $\alpha\neq0$, the weight $w_c$ appearing in $T(c)$ depends on the level $c$, so that no single primitive is available. The proof of Lemma \ref{lemmino} replaces the integration by parts with a step-by-step transfer at the points $c_{2k-2}$, where the coefficients $g_k(c_{2k-1})\ge0$ play the role of the increments of the weight $t^2$, and the monotonicity of $g_k$ plays the role of the monotonicity of the weight.\end{remark}

The following strict version of Lemma \ref{lemmino} will be used to characterize the equality cases.

\begin{lemma}\label{lemmino strict}
Under the assumptions of Lemma \ref{lemmino}, if $\int_L^0\delta(t)\,t^2\,dt=0$, then $\delta\equiv0$ in $[L,0]$.
\end{lemma}

\begin{proof}
We argue by induction on $N$. If $N=1$, then $\delta$ has constant sign and zero mean, so $\delta\equiv0$. Let $N\ge2$ and assume the claim for partitions with fewer than $N$ intervals. If $\delta\le0$ in $[L,a_{N-1}]$, Step 1 of the proof of Lemma \ref{lemmino} shows that $\delta\equiv0$ there, and the point $a_{N-1}$ can be removed; the claim follows from the induction hypothesis. Hence we may assume $\delta\ge0$ in $[L,a_{N-1}]$.

If $\delta\ge0$ in $[a_1,0]$, the proof of Lemma \ref{lemmino} (with $P=a_1$) gives $\int_L^{a_1}\delta(t)\,t^2\,dt\ge0$; since also $\int_{a_1}^0\delta(t)\,t^2\,dt\ge0$, both integrals vanish, and $\delta\equiv0$ in $[a_1,0]$ because $\delta$ is continuous and nonnegative there and $t^2>0$ for $t<0$.

If $\delta\le0$ in $[a_1,0]$, then $P=0$, $w_P\equiv1$, $c_1=a_1$, $g_1(t)=t^2$, and the proof of Lemma \ref{lemmino} gives
\[
0=\int_L^0\delta(t)\,t^2\,dt=\int_{a_1}^0\delta(t)\,\big(t^2-a_1^2\big)\,dt+\Big[\int_L^{a_1}\delta(t)\big(t^2-a_1^2\big)\,dt\Big],
\]
where we used $T(0)=0$, and the term in square brackets is nonnegative by \eqref{claim k} and the subsequent steps. The first integral is nonnegative as well, since $\delta\le0$ and $t^2-a_1^2<0$ in $(a_1,0]$; hence it vanishes, and $\delta\equiv0$ in $[a_1,0]$.

In both cases $\delta\equiv0$ in $[a_1,0]$. Merging $[a_1,0]$ with the adjacent interval $[a_2,a_1]$ we obtain a partition with $N-1$ intervals which still satisfies the assumptions of Lemma \ref{lemmino} (the left endpoints of the intervals where $\delta\ge0$ are among the original ones), and the induction hypothesis gives $\delta\equiv0$ in $[L,0]$.
\end{proof}


\section{Main properties of the energy functional}\label{sec:Q}
To better understand the main results, we state a series of properties satisfied by the energy functional $Q_{\Omega}(u; \alpha)$ introduced in \eqref{Q(a,O)}.

\begin{theorem}\label{thm:max}
    Let $\alpha<\sigma_1(\Omega)$ and assume that the unique solution $U_\alpha$ to problem \eqref{Problem} belongs to $\Phi_0(\Omega)$ (this is always the case if $\alpha$ is non-degenerate, see Remark \ref{rem:degenerate}). Then $U_{\alpha}$ maximizes the functional $Q_{\Omega}(\cdot\,;\alpha)$, that is
    \[Q_{\Omega}(U_{\alpha};\alpha) \ge Q_{\Omega}(u;\alpha), \]
    for every $u \in \Phi_0(\Omega)$. Consequently,
    \[Q(\alpha,\Omega) := \max_{u \in \Phi_0(\Omega)} Q_{\Omega}(u;\alpha) = Q_{\Omega}(U_{\alpha};\alpha) = 2\int_{\Omega} (-U_{\alpha}) \,dx.\]
\end{theorem}

\begin{proof}
    Since $U_\alpha$ solves \eqref{Problem} and $\det D^2U_\alpha=1+\alpha U_\alpha^2$, a straightforward computation leads to
    \[
        Q_{\Omega}(U_{\alpha};\alpha) = 2\int_{\Omega} (-U_{\alpha}) \, dx.
    \]
    We distinguish two cases according to the sign of $\alpha$.

    \medskip
    \noindent\emph{Case $\alpha \le 0$.}
    Let $B$ be the trilinear form of Remark \ref{rem:symmetry}. We have
    \[
        B(u,u,u)=2\int_\dom (-u)\det D^2u \, dx,\qquad
        B(U_\alpha,U_\alpha,U_\alpha)=2\left[\int_\dom (-U_\alpha)\,dx + \alpha\int_\dom(-U_\alpha)^3\,dx\right],
    \]
    and
    \[
        B(u,U_\alpha,U_\alpha)=2\left[\int_\dom (-u)\,dx + \alpha\int_\dom(-u)\,U_\alpha^2\,dx\right].
    \]
    For every $u \in \Phi_0(\dom)$, let $w=u-U_\alpha$ and $z=u+2U_\alpha$.
    Using the multilinearity and the symmetry of $B$, we have
    \[
        B(w,w,z)=B(u,u,u)-3B(u,U_\alpha,U_\alpha)+2B(U_\alpha,U_\alpha,U_\alpha).
    \]
    Thus
    \begin{align*}
        Q_\Omega(U_\alpha;\alpha)-Q_\Omega(u;\alpha)=
        &-\frac{1}{2}B(U_\alpha,U_\alpha,U_\alpha)
        +\alpha\int_\Omega (-U_\alpha)^3\,dx
        +3\int_\Omega (-U_\alpha)\,dx\\
        &+\frac{1}{2}B(u,u,u)
        -\alpha\int_\Omega (-u)^3\,dx
        -3\int_\Omega (-u)\,dx \\
        =&\frac{1}{2}B(w,w,z)+\frac{3}{2}B(u,U_\alpha,U_\alpha)-\frac{3}{2}B(U_\alpha,U_\alpha,U_\alpha)\\
        &+\alpha\int_\Omega (-U_\alpha)^3\,dx
        +3\int_\Omega (-U_\alpha)\,dx-\alpha\int_\Omega (-u)^3\,dx
        -3\int_\Omega (-u)\,dx\\
        =&\frac{1}{2}B(w,w,z)-\alpha\left[2\int_\dom (-U_\alpha)^3\,dx +\int_\dom (-u)^3\,dx-3\int_\dom(-u)\,U_\alpha^2\,dx \right].
    \end{align*}
    We observe that, for every $x,y \in \R$, it holds $2x^3+y^3-3x^2y=(x-y)^2(2x+y)$.
    Hence, choosing $x=-U_\alpha$ and $y=-u$, we get
    \begin{eqnarray*}
        Q_\Omega(U_\alpha;\alpha)-Q_\Omega(u;\alpha)&=&
        \frac{1}{2}B(w,w,z)-\alpha\int_\dom (u-U_\alpha)^2(-2U_\alpha-u)\,dx
        \\
        &=&\frac{1}{2}B(w,w,z)-\alpha\int_\dom (-z)\,w^2\,dx.
    \end{eqnarray*}
    Since $z=u+2U_\alpha$ is convex and nonpositive, Remark \ref{rem:symmetry} gives $B(w,w,z)\ge0$, and $(-z)w^2 \ge 0$. Therefore, for every $\alpha\le0$ and every $u \in \Phi_0(\dom)$, we obtain
    \[Q_\dom(U_\alpha;\alpha)\ge Q_\dom(u;\alpha),\]
    with equality only if $\nabla w\equiv0$, that is $u=U_\alpha$.

    \medskip
    \noindent\emph{Case $\alpha > 0$.}
    Consider the map $F : \Phi_0(\dom) \to \Phi_0(\dom)$ defined by $F(v) = u$, where $u$ is the unique convex solution to
    \begin{equation*}
        \begin{cases}
            \det D^2 u = 1 + \alpha v^2 & \text{in } \dom \\
            u = 0 & \text{on } \partial\dom.
        \end{cases}
    \end{equation*}
    The right-hand side belongs to $C^{1,1}(\overline\Omega)$ and it is bounded from below by $1$, so that $u\in C^{2,\beta}(\overline\Omega)\subset\Phi_0(\Omega)$ by the global estimates of \cite{TW08b} (see also \cite{CNS84}). Moreover, by the comparison principle for the Monge--Amp\`ere equation with prescribed right-hand side, $F$ is order preserving: if $v_1\le v_2\le0$, then $v_1^2\ge v_2^2$, hence $\det D^2F(v_1)\ge\det D^2F(v_2)$ and $F(v_1)\le F(v_2)$. Let us initially prove that 
the energy increases along $F$. Let $v\in\Phi_0(\Omega)$ and $u=F(v)$. Since $\int_\Omega(-v)\det D^2u\,dx=\int_\Omega(-v)\,dx+\alpha\int_\Omega(-v)^3\,dx$, we have
    \begin{align*}
        Q_\dom(v;\alpha)
        &= -\int_\dom (-v)\det D^2 v\,dx + 3\alpha\int_\dom (-v)^3\,dx - 2\alpha\int_\dom (-v)^3\,dx + 3\int_\dom (-v)\,dx \\
        &= -\int_\dom (-v)\det D^2 v\,dx + 3\int_\dom (-v)\det D^2u\,dx - 2\alpha\int_\dom (-v)^3\,dx.
    \end{align*}
    Using Lemma \ref{lem:CS per D^2u} in the second term, we get
    \begin{align*}
        Q_\Omega(v;\alpha) \le& -\int_\Omega (-v)\det D^2 v \,dx + 3\left(\int_\Omega (-v)\det D^2 v \,dx\right)^{\frac{1}{3}}\left(\int_\Omega (-u)\det D^2 u \,dx\right)^{\frac{2}{3}}\\
        & - 2\alpha\int_\Omega (-v)^3 \,dx.
    \end{align*}
    For a fixed $b \ge 0$, the function $h_b(a) = -a + 3a^{\frac{1}{3}}b^{\frac{2}{3}}$, $a \ge 0$, satisfies $h_b(a) \leq h_b(b) = 2b$. Hence
    \begin{eqnarray*}
        Q_\Omega(v;\alpha) &\le& 2\int_\Omega (-u)\det D^2 u \,dx - 2\alpha\int_\Omega (-v)^3 \,dx
        \\
        &=& 2\int_\Omega (-u)(1+\alpha v^2) \,dx - 2\alpha\int_\Omega (-v)^3 \,dx.
    \end{eqnarray*}
    On the other hand,
    \[
    Q_\Omega(u;\alpha)=-\int_\Omega(-u)(1+\alpha v^2)\,dx+\alpha\int_\Omega(-u)^3\,dx+3\int_\Omega(-u)\,dx .
    \]
    Consequently, evaluating the difference, we get
    \begin{align*}
        Q_\Omega(v;\alpha) - Q_\Omega(u;\alpha)
        &\le 3\int_\Omega (-u)(1+\alpha v^2)\,dx - 2\alpha\int_\Omega (-v)^3\,dx - \alpha\int_\Omega (-u)^3 \,dx - 3\int_\Omega (-u) \,dx \\
        &= -\alpha \left(\int_\Omega (-u)^3 \,dx + 2\int_\Omega (-v)^3 \,dx - 3\int_\Omega (-u)v^2 \,dx\right)\\
        &= -\alpha\int_\Omega (u-v)^2(-u-2v)\,dx\ \le\ 0,
    \end{align*}
    where we used the identity of the previous case, $2x^3+y^3-3x^2y=(x-y)^2(2x+y)$, with $x=-v$ and $y=-u$. Hence
    \begin{equation}\label{energy increases}
        Q_\Omega(v;\alpha) \le Q_\Omega\bigl(F(v);\alpha\bigr)\qquad\text{for every }v\in\Phi_0(\Omega).
    \end{equation}
Now, we construct three recursively defined sequences.

    \textbf{1)} Set $\varphi_0 = 0$ and $\varphi_n = F(\varphi_{n-1})$ for $n\ge1$. Then $\varphi_1\le\varphi_0$ and, by induction, since $F$ is order preserving, $\{\varphi_n\}$ is a nonincreasing sequence. Moreover $U_\alpha\le0=\varphi_0$ implies $U_\alpha=F^n(U_\alpha)\le F^n(\varphi_0)=\varphi_n$ for every $n$. Hence $U_\alpha\le\varphi_n\le0$, and $\varphi_n$ converges pointwise to a convex function $\varphi$ with $U_\alpha\le\varphi\le0$; in particular $\varphi$ is continuous in $\overline\Omega$ and vanishes on $\partial\Omega$, and by Dini's theorem the convergence is uniform. By the stability of Aleksandrov solutions under uniform convergence, $\varphi$ solves $\det D^2\varphi=1+\alpha\varphi^2$ in the Aleksandrov sense. Since $\varphi$ is convex and $U_\alpha\le\varphi\le0$, for every $x\in\Omega$ we have $|\nabla\varphi(x)|\le|\varphi(x)|/\dist(x,\partial\Omega)\le|U_\alpha(x)|/\dist(x,\partial\Omega)$, which is bounded by Lemma \ref{lem:boundary}; hence $\varphi$ is Lipschitz continuous in $\overline\Omega$, the right-hand side is Lipschitz continuous and bounded from below by $1$, and, by the uniqueness of Aleksandrov solutions with prescribed right-hand side and the global regularity theory for the Monge--Amp\`ere equation \cite{TW08b}, $\varphi\in C^{2,\beta}(\overline\Omega)$. By uniqueness of the solution to \eqref{Problem}, $\varphi=U_\alpha$.

    \textbf{2)} Let $v\in\Phi_0(\Omega)$, set $\psi_0 = v$ and $\psi_n = F(\psi_{n-1})$ for $n \ge 1$. Since $\psi_0 \le \varphi_0$, by induction $\psi_n \le \varphi_n$ for all $n \ge 0$. However, $\{\psi_n\}$ is not necessarily monotone.

    \textbf{3)} Let $t\ge1$ and set $\chi_0 = t U_\alpha$, $\chi_n=F(\chi_{n-1})$ for $n\ge1$. We have
    \[
        \det D^2 \chi_0 = t^2(1 + \alpha U_\alpha^2) = t^2 + \alpha(t U_\alpha)^2 \ge 1 + \alpha \chi_0^2 = \det D^2\chi_1,
    \]
    so that $\chi_1 \ge \chi_0$ by the comparison principle and, by induction, $\{\chi_n\}$ is nondecreasing. Since $\chi_0\le U_\alpha$, we also have $\chi_n\le F^n(U_\alpha)=U_\alpha$. As in step 1), $\chi_n$ converges uniformly to $U_\alpha$.

    We now show that there exists $t \ge 1$ such that $t U_\alpha \le v$. By Lemma \ref{lem:boundary}, applied to $v$ and to $U_\alpha$,
    \[
        \frac{-v(x)}{-U_\alpha(x)} \le \frac{L_v\,\diam\Omega}{|\min_\Omega U_\alpha|},\qquad x\in\Omega,
    \]
    where $L_v$ is the Lipschitz constant of $v$. It suffices to choose $t = \max\big\{L_v\diam\Omega/|\min U_\alpha|, 1\big\}$. Then $\chi_0 \le \psi_0 \le \varphi_0$ and, since $F$ is order preserving,
    \[
        \chi_n \le \psi_n \le \varphi_n \qquad \text{for every } n \ge 0.
    \]
    By the squeeze theorem, $\psi_n \to U_\alpha$ uniformly in $\overline\Omega$.

Finally, since $\det D^2\psi_n=1+\alpha\psi_{n-1}^2$, being the convergence of $\psi_n$ to $U_\alpha$ uniform, we have
    \[
    Q_\Omega(\psi_n;\alpha)=-\int_\Omega(-\psi_n)\big(1+\alpha\psi_{n-1}^2\big)\,dx+\alpha\int_\Omega(-\psi_n)^3\,dx+3\int_\Omega(-\psi_n)\,dx\ \longrightarrow\ Q_\Omega(U_\alpha;\alpha).
    \]
  At this point, from \eqref{energy increases} we can deduce
    \[
        Q_\Omega(v;\alpha) \le Q_\Omega(\psi_1;\alpha) \le \cdots \leq Q_\Omega(\psi_n;\alpha) \to Q_\Omega(U_\alpha;\alpha) \quad \text{as } n \to \infty,
    \]
    that is $Q_\dom(U_\alpha;\alpha)\ge Q_\dom(v;\alpha)$ for every $v \in \Phi_0(\dom)$.
\end{proof}

\begin{remark}
While we prove that the solution $U_\alpha$ achieves the maximum through a direct and explicit computation in dimension two, this result could alternatively be proved via the logarithmic gradient-flow method developed by Tso in \cite{Tso1990}. Specifically, noting that the functional considered by Tso corresponds to our functional reversed in sign up to a multiplicative constant (so that minimization there parallels maximization here), one can study an associated parabolic problem characterized by a logarithmic flow and construct a maximizing sequence depending on time. By indexing a family of sequences by the time parameter, these maximizing sequences turn out to solve Monge--Amp\`ere-type problems whose initial datum is precisely the solution to the original (non-flow) Monge--Amp\`ere problem. Applying Wang's a priori estimates up to $C^3(\overline{\dom})$ \cite{W}, we can invoke the Ascoli--Arzel\`a theorem and pass to the limit, showing that such a sequence provides a maximizing sequence of solutions converging to the maximizer. In the two-dimensional setting, however, we chose to present a direct proof that reaches the same conclusion by explicit calculation.
\end{remark}

\begin{lemma}
    For every $\alpha<\sigma_1(\Omega)$, the functional $Q_{\Omega}(\cdot \,;\alpha)$ is bounded from above in $\Phi_0(\Omega)$.
\end{lemma}

\begin{proof}
    Using the generalized Young's inequality, we get
    \[
        Q_{\Omega}(u;\alpha) \le -\int_{\Omega} (-u) \det D^2 u \, dx + (\alpha+\varepsilon) \int_{\Omega} (-u)^3\, dx + C_{\varepsilon}|\Omega|.
    \]
    Since $\alpha < \sigma_{1}(\Omega)$ by hypothesis, we can choose
    $\varepsilon > 0$ sufficiently small such that
    $\alpha+\varepsilon<\sigma_{1}(\Omega)$.
    By the variational characterization \eqref{var sigma} of the first eigenvalue,
    \[
        -\int_{\Omega} (-u) \det D^{2}u\,dx + (\alpha+\varepsilon)
        \int_{\Omega} (-u)^{3}\,dx \le 0.
    \]
    Hence
    $
        Q_{\Omega}(u;\alpha)\le C_{\varepsilon}|\Omega|
    $
    for every $u\in \Phi_{0}(\Omega)$.
\end{proof}

\begin{remark}We refer to $Q(\alpha,\dom)$ as the \emph{generalized torsional rigidity} of $\dom$, since, when $\alpha = 0$, we recover a suitable power of the classical torsional rigidity for the Monge--Amp\`ere operator: $Q(0,\Omega)=2\sqrt{T(\Omega)}$.
\end{remark}

\begin{lemma}\label{lemmaq}
    $Q(\alpha, \Omega)<+\infty$ if and only if $\alpha<\sigma_1(\Omega).$
\end{lemma}
\begin{proof}
    If $\alpha < \autov$, the functional $Q_\Omega(\cdot\,;\alpha)$ is bounded from above.
    Conversely, assume by contradiction that $\alpha \ge \sigma_1(\Omega)$.
    Let $u_1$ be a negative convex eigenfunction corresponding to the first eigenvalue $\sigma_1(\Omega)$, and consider the test function $\varphi = k u_1$, $k>0$.
    Evaluating the functional at $\varphi$, we obtain
    \begin{align*}
        Q_{\Omega}(\varphi;\alpha) &= k^3\left[-\int_{\Omega} (-u_1) \det D^2u_1\,dx + \alpha \int_{\Omega} (-u_1)^3\,dx \right]\,+ 3k\int_{\Omega} (-u_1)\,dx\\
        &\ge\ 3k\int_{\Omega}\,(-u_1)\,dx \longrightarrow +\infty
    \end{align*}
    as $k \to +\infty$, so that $\sup_{\Phi_0(\Omega)}Q_\Omega(\cdot\,;\alpha)=+\infty$, a contradiction.
\end{proof}

\begin{lemma}
\label{positivita e crescenza rispetto a Omega di Q(a,Omega)}
    $Q(\alpha,\Omega)$ is positive and increasing with respect to $\alpha$. Moreover:
    \begin{enumerate}
    \item if $\Omega_1\subseteq\Omega_2$ satisfy the standing assumptions and $\alpha<\sigma_1(\Omega_2)$ is non-degenerate for $\Omega_1$ and $\Omega_2$ (for instance, $\alpha\ge0$), then the solutions $u_1$, $u_2$ of \eqref{Problem} in $\Omega_1$, $\Omega_2$ satisfy $u_2\le u_1$ in $\Omega_1$, and $Q(\alpha,\Omega_1)\le Q(\alpha,\Omega_2)$;
    \item for every $\alpha$, the function $r\mapsto Q(\alpha,B_r)$ is nondecreasing, where $B_r$ is the disk of radius $r$ centered at the origin (with the convention $Q(\alpha,B_r)=+\infty$ if $\alpha\ge\sigma_1(B_r)$).
    \end{enumerate}
\end{lemma}

\begin{proof}
    Since $U_{\alpha} <0$ in $\Omega$, $Q(\alpha,\Omega)$ is positive. For every $u\in\Phi_0(\Omega)$ the function $\alpha\mapsto Q_\Omega(u;\alpha)$ is increasing, so $Q(\alpha,\Omega)$, being the supremum of increasing functions, is nondecreasing in $\alpha$; it is actually increasing, since $\frac{d}{d\alpha}Q(\alpha,\Omega)=\int_\Omega(-U_\alpha)^3\,dx>0$ by Lemma \ref{lem:derivative} below.

    (1) Note that $\alpha<\sigma_1(\Omega_2)\le\sigma_1(\Omega_1)$. If $\alpha\le0$, the function $v=u_2|_{\Omega_1}$ satisfies $\det D^2v=(1+\alpha v^2)_+$ in $\Omega_1$ and $v\le0$ on $\partial\Omega_1$; since the right-hand side is nondecreasing in $v$, the comparison principle gives $v \le u_1$ in $\Omega_1$. If $\alpha\ge0$, let $\{\varphi_n^1\}$ and $\{\varphi_n^2\}$ be the Picard iterates starting from $0$ in $\Omega_1$ and $\Omega_2$, respectively, as in step 1) of the proof of Theorem \ref{thm:max}; they converge uniformly to $u_1$ and $u_2$. We have $\varphi_0^2=\varphi_0^1=0$ and, if $\varphi_n^2\le\varphi_n^1\le0$ in $\Omega_1$, then
    \[
    \det D^2\varphi_{n+1}^2=1+\alpha(\varphi_n^2)^2\ \ge\ 1+\alpha(\varphi_n^1)^2=\det D^2\varphi_{n+1}^1\quad\text{in }\Omega_1,
    \]
    and $\varphi_{n+1}^2\le0=\varphi_{n+1}^1$ on $\partial\Omega_1$, so that $\varphi_{n+1}^2\le\varphi_{n+1}^1$ in $\Omega_1$ by the comparison principle. Letting $n\to\infty$ we get $u_2\le u_1$ in $\Omega_1$. In both cases,
    \[
        \int_{\Omega_1} (-u_1) \, dx \le \int_{\Omega_1} (-u_2) \, dx \le \int_{\Omega_2} (-u_2)\,dx.
    \]

    (2) If $r<s$ and $\alpha<\sigma_1(B_s)$, this is item (1) with $\Omega_1=B_r$, $\Omega_2=B_s$; if $\alpha\ge\sigma_1(B_s)$ there is nothing to prove. (For very negative $\alpha$, where the non-degeneracy may fail, one can argue directly: with $\lambda=s/r$ and $u(x)=u_r(x/\lambda)$, $u_r$ being the solution in $B_r$, a change of variables gives $Q_{B_s}(u;\alpha)=-\lambda^{-2}\int_{B_r}(-u_r)\det D^2u_r\,dy+3\lambda^2\int_{B_r}G(u_r)\,dy\ge Q(\alpha,B_r)$, where $G(s)=\int_s^0(1+\alpha\tau^2)\,d\tau\ge0$ for $u_r\le s\le0$ by \eqref{stima L^inf Ualpha}.)
\end{proof}

\begin{remark}
\label{bound Q(a,Omega) per simmetrizzazione}
    The quantity $Q(\alpha,\Omega)$ satisfies the following inequalities:
    \begin{enumerate}
        \item $Q(\alpha,\Omega)\le Q(\alpha,\Omega^\bigstar)$, for $0\le\alpha<\sigma_1(\Omega^\bigstar)$;
        \item $Q(\alpha,\dom)\ge Q(\alpha,\Omega^\sharp)$, for $\alpha < \sigma_1(\Omega)$.
    \end{enumerate}
    To prove (1), it suffices to apply  \eqref{p-norm1} and \eqref{PS MA} to $U_\alpha$ (here $\alpha\ge0$ is needed). To prove (2), let $V$ be the solution of \eqref{Problem} in $\Omega^\sharp$ (note that $\alpha<\sigma_1(\Omega)\le\sigma_1(\Omega^\sharp)$), let $V_\Omega$ be the function obtained from $V$ through Lemma \ref{lem:desym} (with $K=\Omega^\sharp$ and $L=\Omega$), and let $\{V_k\}\subset\Phi_0(\Omega)$ be the sequence given by Lemma \ref{lem:approx desym}. By Lemma \ref{lem:approx desym}, \eqref{RPS MA} and the equimeasurability of $V$ and $V_\Omega$, we get
\[
Q(\alpha,\Omega)\ge\lim_{k\to\infty}Q_\Omega(V_k;\alpha)=Q_\Omega(V_\Omega;\alpha)\ge Q_{\Omega^\sharp}(V;\alpha)=Q(\alpha,\Omega^\sharp).
\]
\end{remark}

\bigskip
In order to prove the continuity and the differentiability of the functional $Q(\alpha, \dom)$ with respect to the parameter $\alpha$, for $\eps\in\R$ with $|\eps|$ small and $\alpha+\eps<\sigma_1(\Omega)$ we let $U_\eps$ be the solution to the problem
\begin{equation} \label{epsProblem}
\begin{cases}
    \det D^2 U_\varepsilon = \big((\alpha + \varepsilon)U_\varepsilon^2 + 1\big)_+ & \text{in } \Omega \\
    U_\varepsilon = 0 & \text{on } \partial \Omega \\
    U_\varepsilon \text{ convex } & \text{in } \Omega.
\end{cases}
\end{equation}

\begin{lemma}\label{lem:continuity}
     The functional $Q(\alpha,\Omega)$ is continuous with respect to $\alpha$.
\end{lemma}

\begin{proof}
Exploiting the uniform estimates on the family of functions $\{U_\eps\}$ and on their gradients $\{\nabla U_\eps\}$ proved in \cite{W}, we derive that the family $\{U_\varepsilon\}$ is uniformly bounded up to $C^3(\overline{\Omega})$. Therefore, using Ascoli-Arzel\`a Theorem and the uniqueness of the solution to \eqref{Problem}, up to a subsequence, $U_\varepsilon$ converges strongly to $U_{\alpha}$ in the $C^2(\overline{\Omega})$ norm. 
    Hence, 
    \begin{equation*}
        Q(\alpha+\varepsilon,\Omega)-Q(\alpha,\Omega) = 2 \int_{\Omega} (-U_{\varepsilon}) \, dx - 2 \int_{\Omega} (-U_{\alpha})\,dx \longrightarrow 0, \qquad \text{ as } \varepsilon \to 0.
    \end{equation*}
\end{proof}

\begin{lemma}\label{lem:derivative}
    The functional $Q(\alpha,\Omega)$ is differentiable with respect to $\alpha$. In particular,
    \[\frac{d}{d\alpha}Q(\alpha,\Omega) = \int_{\Omega} (-U_{\alpha})^3\,dx.\]
\end{lemma}

\begin{proof}
    Since $U_\varepsilon$ is a maximizer of
    $Q_\Omega(\cdot \,;\alpha+\varepsilon)$, we have $Q(\alpha+\varepsilon,\Omega) \geq Q_\Omega(U_\alpha;\alpha+\varepsilon)=Q(\alpha,\Omega)+\eps\int_\Omega(-U_\alpha)^3\,dx$.
    Conversely, since $U_\alpha$ maximizes $Q_\Omega(\cdot\,;\alpha)$, we have $Q(\alpha,\Omega) \geq Q_\Omega(U_\varepsilon;\alpha)=Q(\alpha+\eps,\Omega)-\eps\int_\Omega(-U_\eps)^3\,dx$.
    Hence, for $\eps>0$,
    \[
        \int_\Omega (-U_\alpha)^3\,dx \leq \frac{Q(\alpha+\varepsilon,\Omega)-Q(\alpha,\Omega)}{\varepsilon} \leq \int_\Omega (-U_\varepsilon)^3\,dx,
    \]
    while for $\eps<0$ the two inequalities are reversed. Since $U_\eps\to U_\alpha$ uniformly,
    \[
        \lim_{\varepsilon\to0} \int_\Omega (-U_\varepsilon)^3\,dx = \int_\Omega (-U_\alpha)^3\,dx,
    \]
    and 
    $$
    \lim_{\varepsilon \to 0} \frac{Q(\alpha+\varepsilon,\Omega)-Q(\alpha,\Omega)}{\varepsilon}=\int_\Omega (-U_\alpha)^3\,dx.
    $$
\end{proof}

\begin{remark} \label{remark}
    Let $\dom$ be as in the standing assumptions. Then:
    \begin{enumerate}
        \item $\lim\limits_{\alpha\to(\sigma_1(\dom))^-} Q(\alpha,\Omega) = +\infty$;
        \item $\lim\limits_{\alpha\to -\infty} Q(\alpha,\Omega) = 0$.
    \end{enumerate}
\end{remark}

\begin{proof} $ $
    \begin{enumerate}
        \item Let $\varphi \in C^\infty(\dom) \cap C^{1,1}(\overline{\dom})$ be a negative convex eigenfunction associated with $\sigma_1(\dom)$, normalized so that $\|\varphi\|_{L^3(\dom)} = 1$, and set
        $
            k = \int_\dom (-\varphi)\,dx > 0.
        $
        Testing the equation with $\varphi$ yields
        $
            \int_\dom (-\varphi)\det D^2\varphi\,dx =\sigma_1(\dom).
        $
        For any $t > 0$ we have
        \begin{equation*}
            Q(\alpha,\dom) \ge Q_\dom(t\varphi;\alpha) = -\bigl(\sigma_1(\dom) - \alpha\bigr)t^3 + 3kt.
        \end{equation*}
        Let $f(t)=-\bigl(\sigma_1(\dom) - \alpha\bigr)t^3 + 3kt$ for $t>0$. It attains its maximum at
        $
            \overline{t} = \left( \frac{k}{\sigma_1(\dom) - \alpha} \right)^{1/2},
        $
        and its maximum value is $2k^{3/2}(\sigma_1(\Omega)-\alpha)^{-1/2}$. Therefore
        \[
            Q(\alpha,\dom) \ge \frac{2k^{3/2}}{\sqrt{\sigma_1(\Omega)-\alpha}} \longrightarrow +\infty, \quad \text{ as } \alpha \to \autov^-.
        \]

        \item If $\alpha < 0$, then $\|U_\alpha\|_{L^\infty(\dom)} \le \frac{1}{\sqrt{-\alpha}}$, and hence
        \[
            Q(\alpha,\dom) = 2\int_\Omega(-U_\alpha)\,dx\le \frac{2|\dom|}{\sqrt{-\alpha}} \longrightarrow 0 \quad \text{ as } \alpha \to -\infty.
        \]
    \end{enumerate}
\end{proof}

\begin{proposition}\label{prop:asymptotic}
    Under the same assumptions of Remark \ref{remark}, assume that $U_\alpha\in\Phi_0(\Omega)$ for $\alpha$ negative with $|\alpha|$ large. Then
    \[
    \lim\limits_{\alpha\to -\infty} \sqrt{-\alpha}\,Q(\alpha,\Omega) = 2|\dom|.
    \]
\end{proposition}
\begin{proof}
        Let $\alpha<0$. By the arithmetic--geometric mean inequality and since $0\le-\alpha U_\alpha^2\le1$, we have
        \[
            \frac{\Delta U_\alpha}{2} \ge \sqrt{\det D^2 U_\alpha} = \sqrt{1 + \alpha U_\alpha^2} \ge 1 - \sqrt{-\alpha}\,(-U_\alpha) \quad \text{in } \dom,
        \]
        where we used $\sqrt{1-a^2}\ge1-a$ for $a\in[0,1]$. It follows that
        \[
            -\Delta (-U_\alpha) \ge 2 - 2\sqrt{-\alpha}\,(-U_\alpha) \quad \text{in } \dom.
        \]
        Let $w \in H_0^1(\dom)$ be the solution to
        \[
            \begin{cases}
                -\Delta w = 2 - 2\sqrt{-\alpha}\,w & \text{in } \dom, \\
                w = 0 & \text{on } \partial\dom.
            \end{cases}
        \]
        The function $z = -U_\alpha - w$ satisfies $-\Delta z+2\sqrt{-\alpha}\,z\ge0$ in $\Omega$ and $z=0$ on $\partial\Omega$, so that, by the maximum principle, $z \ge 0$ in $\Omega$, that is  $-U_\alpha \ge w$ in $\dom$ . The function $\psi = \frac{w}{2}$ solves
        \[
            \begin{cases}
                -\Delta \psi = 1 - 2\sqrt{-\alpha}\,\psi & \text{in } \dom, \\
                \psi = 0 & \text{on } \partial\dom.
            \end{cases}
        \]
   We are now able to connect our functional to the one used by Kohler-Jobin in \cite{KJ} and recalled in \eqref{KJ gen}.        
        Denoting by $U$ the unique solution to the problem
         \begin{equation} \label{auxKJ}
            \begin{cases}
                -\Delta u = \beta u + 1 & \text{in } \dom \\
                u = 0 & \text{on } \partial\dom,
            \end{cases}
        \end{equation}
    we get
        \[
            \mathcal{K}(\beta,\dom) =  \int_\dom U \,dx.
        \]
        In terms of $\mathcal{K}$, we have
        $$
            \int_{\dom} |\psi| \,dx = \mathcal{K}\bigl(-2\sqrt{-\alpha},\dom\bigr),
        $$
        and therefore
        \[
            Q(\alpha,\dom) = 2\int_{\dom} (-U_\alpha)\,dx \ge 2\int_{\dom} |w|\,dx = 4\int_{\dom} |\psi| \,dx = 4\,\mathcal{K}\bigl(-2\sqrt{-\alpha},\dom\bigr).
        \]
        Using the asymptotic behavior $\lim\limits_{\beta \to -\infty} (-\beta)\,\mathcal{K}(\beta,\dom) = |\dom|$ established in~\cite{KJ}, we obtain
        \[
            \liminf\limits_{\alpha \to -\infty} \sqrt{-\alpha}\,Q(\alpha,\dom) \ge \lim\limits_{\alpha \to -\infty} 4\sqrt{-\alpha}\,\mathcal{K}\bigl(-2\sqrt{-\alpha},\dom\bigr) = 2|\dom|.
        \]
        On the other hand, by item (2) of Remark \ref{remark}, $\sqrt{-\alpha}\,Q(\alpha,\dom) \le 2|\dom|$, and the claim follows.
\end{proof}


\section{The case \texorpdfstring{$\dom = B_R$}{Omega = B R}} \label{4}

In this section, we study the case where the domain is the disk $\BR \subset \R^2$ centered at the origin with radius $R > 0$.
Let $V \in \Phi_0(\BR)$ be the solution to the problem \eqref{Problem} in $\BR$, with $\alpha <\sigma_1(\BR)$.
We define the energy functional evaluated on the disk as a function of two variables, namely
    \[
        \mathcal{Q}(\alpha, R) = Q(\alpha, B_R) = 2\int_{\BR} (-V) \, dx.
    \]
By Lemma \ref{lemmaq} $\mathcal{Q}(\alpha,R) < +\infty$ if and only if $\alpha < \sigma_1(\BR) = \sigma_1(B_1)/R^4$. Consequently, $\mathcal{Q}(\alpha,R)$ is finite either when $\alpha \le 0$ and $R > 0$, or when $\alpha > 0$ and $0 < R < \overline{R}$, where $\overline{R} = \bigl(\sigma_1(B_1)/\alpha\bigr)^{1/4}$.

By scaling, $Z(x) = R^{-2}V(Rx) \in \Phi_0(B_1)$ solves the problem on $B_1$ with parameter $\alpha R^4 < \sigma_1(B_1)$. Changing variables gives
\begin{equation*}
    Q(\alpha R^4, B_1) = \frac{1}{R^4}Q(\alpha,\BR),
\end{equation*}
and therefore
\[
    \mathcal{Q}(\alpha,R) = R^4\,Q(\alpha R^4,B_1)=R^4 \,\mathcal{Q}(\alpha R^4,1).
\]
Moreover, by Lemma \ref{lem:derivative}, $\mathcal{Q}$ is of class $C^1$ in its domain of definition, and
\begin{equation}\label{dQdR}
\frac{\partial \mathcal{Q}}{\partial R}(\alpha,R)=4R^3\Big[Q(\alpha R^4,B_1)+\alpha R^4\int_{B_1}(-Z)^3\,dx\Big]=4R^3\int_{B_1}(-Z)\big(2+\alpha R^4 Z^2\big)\,dx\ >0,
\end{equation}
since $2+\alpha R^4\, Z^2\ge1$ (for $\alpha<0$ this follows from $1+\alpha R^4\, Z^2\ge0$).

Hence, for any fixed $\alpha < \sigma_1(\dom)$, the map $R \mapsto \mathcal{Q}(\alpha,R)$ is strictly increasing and continuous on its domain of definition, with
\[
    \lim\limits_{R \to 0^+} \mathcal{Q}(\alpha,R) = 0
    \qquad \text{and} \qquad
    \lim\limits_{R \to \overline{R}^-} \mathcal{Q}(\alpha,R) = +\infty
\]
(taking $\overline{R} = +\infty$ when $\alpha \le 0$; the second limit follows from  item (1) of Remark \ref{remark} and the scaling law). By the intermediate value theorem, $\mathcal{Q}(\alpha,\cdot)$ attains every value in $(0,+\infty)$. Hence, for fixed $\alpha<\autov$, there exists a unique radius $R(\alpha) > 0$ such that
\[
    \mathcal{Q}(\alpha,R(\alpha)) = Q(\alpha,B_{R(\alpha)}) = Q(\alpha,\dom).
\]
By \eqref{dQdR} and the implicit function theorem, $R(\alpha)$ is a $C^1$ function of $\alpha$. In particular,
\[
    Q(\alpha,B_{R(\alpha)}) = 2 \int_{B_{R(\alpha)}} (-V_\alpha)\,dx,
\]
where $V_\alpha \in \Phi_0(B_{R(\alpha)})$ is the unique solution to
\begin{equation}
    \label{problema palla bella}
    \begin{cases}
        \det D^2 V_\alpha = \big(1 +\alpha V_\alpha ^2\big)_+ & \text{ in } B_{R(\alpha)} \\
        V_\alpha=0 & \text{ on } \partial B_{R(\alpha)} \\
        V_\alpha \text{ convex } & \text{ in } B_{R(\alpha)},
    \end{cases}
\end{equation}
with $\alpha < \sigma_1(B_{R(\alpha)})$.

\begin{remark}
Notice that, while finding a disk with the same measure as $\dom$ is immediate, since its radius is uniquely determined by $|\dom|$, identifying a disk with the same generalized torsional rigidity $Q(\alpha,\dom)$ is far less direct, since $R(\alpha)$ is defined only implicitly through the dependence of $Q(\alpha,\BR)$ on $R$.
\end{remark}

\begin{remark}
\label{delta(0) negativo}
    By item (2) of Remark \ref{bound Q(a,Omega) per simmetrizzazione}, $\mathcal{Q}(\alpha,R(\alpha))=Q(\alpha,\Omega)\ge Q(\alpha,\Omega^\sharp)$, and since $\mathcal{Q}(\alpha,\cdot)$ is increasing, we get $\Omega^\sharp\subseteq B_{R(\alpha)}$, that is $|\dom|\le|B_{R(\alpha)}|$. Equality holds, for instance, if $\Omega$ is an ellipse, since problem \eqref{Problem} is invariant under area-preserving affine transformations.
\end{remark}

\section{The translated problem and partial domains}\label{sec:translated}
Following the strategy of \cite{KJ}, we consider the translated problem. Let $G$ be a bounded, uniformly convex domain with smooth boundary, let $c\le0$ and let $\alpha<\sigma_1(G)$; if $\alpha<0$ we also assume $c>-1/\sqrt{-\alpha}$. Let $Z \in \Phi_0(G)$ be the solution to
\begin{equation}
    \label{problema traslato}
    \begin{cases}
        \det D^2 Z = \big(1 +\alpha(Z+c)^2\big)_+=g_c(Z)_+ & \text{ in } G \\
        Z=0 & \text{ on } \partial G \\
        Z \text{ convex } & \text{ in } G,
    \end{cases}
\end{equation}
where 
\begin{equation}\label{gc}
g_c(s)=1+\alpha(s+c)^2,\qquad s\le0 .
\end{equation}
Existence and uniqueness can be established as for problem \eqref{Problem}: for $\alpha<0$ the right-hand side is nondecreasing in $Z$ (since $Z+c\le0$), while for $\alpha\ge0$ existence and uniqueness follow from \cite{L} and \cite{Tso1990}. Moreover, for $\alpha <0$, we obtain directly from the equation the bound $|Z+c|\le1/\sqrt{-\alpha}$, that is
\[
    \|Z\|_{L^{\infty}(G)}\le c + \frac{1}{\sqrt{-\alpha}}.
\]
As in Remark \ref{rem:degenerate}, we assume that $Z\in\Phi_0(G)$, which is the case if $g_c(Z)>0$ in $\overline G$. The functional associated with problem \eqref{problema traslato} is
\begin{align*}
    E_G(u,\alpha,c) &=-\int_G (-u) \det D^2u\,dx + 3\int_G(-u)\,dx +\alpha\int_G\big[c^3-(u+c)^3\big]\,dx \\
    &=-\int_G (-u) \det D^2u\,dx + 3\int_G G_c(u)\,dx,\qquad G_c(s)=\int_s^0g_c(\tau)\,d\tau,
\end{align*}
for every $u \in \Phi_0(G)$. We note that $\alpha\big[c^3-(u+c)^3\big]=\alpha(-u)^3+3c\alpha(-u)(u+c)$.

\begin{lemma}
    $E_{G}(\cdot \,,\alpha,c)$ is bounded from above.
\end{lemma}

\begin{proof}
   Let $c \le 0$. Using the generalized Young's inequality on the linear and quadratic terms in $(-u)$, we get, for every $\eps>0$,
    \[
        E_{G}(u,\alpha,c) \le -\int_{G} (-u) \det D^2 u \, dx + (\alpha+\varepsilon) \int_{G} (-u)^3\, dx+C_{\varepsilon}|G|,
    \]
    with $C_\eps$ depending also on $\alpha$ and $c$. Since $\alpha < \sigma_{1}(G)$, we can choose
    $\varepsilon > 0$ such that $\alpha+\varepsilon<\sigma_{1}(G)$, and the variational characterization of the first eigenvalue gives
    $
        E_{G}(u,\alpha,c)\le C_{\varepsilon}|G|
    $
    for every $u\in \Phi_{0}(G)$.
\end{proof}

\begin{theorem} \label{max per E}
    The solution $Z\in \Phi_0(G)$ to \eqref{problema traslato} maximizes the functional $E_{G}(\cdot\,,\alpha,c)$, that is
    \[E_{G}(Z,\alpha,c) \ge E_{G}(u,\alpha,c), \]
    for every $u \in \Phi_0(G)$.
    Consequently, setting
    \[E(\alpha,G,c) = \max_{u \in \Phi_0(G)} E_{G}(u,\alpha,c),\]
    we have
    \[
        E(\alpha,G,c)=E_{G}(Z,\alpha,c) = 2\int_{G} (-Z) \,dx + \alpha c \int_G (-Z)(2c+Z)\,dx.
    \]
\end{theorem}
\begin{proof}
    Since $Z$ solves \eqref{problema traslato}, a straightforward computation gives
    \[
       E_{G}(Z,\alpha,c) = 2\int_{G} (-Z) \,dx + \alpha c \int_G (-Z)(2c+Z)\,dx.
    \]
    The proof of the maximality follows the lines of the proof of Theorem \ref{thm:max}, with $1+\alpha s^2$ replaced by $g_c(s)$; we only indicate the two identities that replace the polynomial identity used there.

    \emph{Case $\alpha\le0$.} For $u\in\Phi_0(G)$, let $w=u-Z$ and $z=u+2Z$. Since $\int_G(-u)\det D^2Z\,dx=\int_G(-u)\,g_c(Z)\,dx$, the same computation as in Theorem \ref{thm:max} gives
    \[
    E_G(Z,\alpha,c)-E_G(u,\alpha,c)=\frac12B(w,w,z)+3\int_G\int_Z^u\big[g_c(s)-g_c(Z)\big]\,ds\,dx .
    \]
    For $\alpha\le0$ the function $g_c$ is nondecreasing on $(-\infty,-c]$, which contains the range of $u$ and $Z$; hence the inner integral is nonnegative, whatever the order of $u$ and $Z$. Since $B(w,w,z)\ge0$, the claim follows. For $c=0$ this identity reduces to the one in Theorem \ref{thm:max}.

    \emph{Case $\alpha>0$.} Let $F_c(v)$ be the solution of $\det D^2u=g_c(v)$ in $G$, $u=0$ on $\partial G$, and let $V=F_c(v)$. Since $\int_G(-v)\det D^2V\,dx=\int_G(-v)\,g_c(v)\,dx$, Lemma \ref{lem:CS per D^2u} and the same argument as in Theorem \ref{thm:max} give
    \[
    E_G(v,\alpha,c)-E_G(V,\alpha,c)\ \le\ 3\int_G\int_v^V\big[g_c(s)-g_c(v)\big]\,ds\,dx\ \le\ 0,
    \]
    because for $\alpha>0$ the function $g_c$ is nonincreasing on $(-\infty,-c]$. The map $F_c$ is order preserving, and for $t\ge1$
    \[
    \det D^2(tZ)=t^2\big(1+\alpha(Z+c)^2\big)\ \ge\ 1+\alpha(tZ+c)^2=\det D^2F_c(tZ),
    \]
    since $|tZ+c|\le|tZ+tc|$. Therefore the three sequences of the proof of Theorem \ref{thm:max} can be constructed in the same way, with $F_c$ in place of $F$; Lemma \ref{lem:boundary} provides $t\ge1$ with $tZ\le v$, and using the same arguments as in the proof of Theorem \ref{thm:max} we identify the limits with $Z$. This gives $E_G(v,\alpha,c)\le E_G(Z,\alpha,c)$ for every $v\in\Phi_0(G)$.
\end{proof}

\begin{lemma}
    $E(\alpha, G, c)<+\infty$ if and only if $\alpha<\sigma_1(G).$
\end{lemma}
\begin{proof}
    If $\alpha < \sigma_1(G)$, since $E_{G}(\cdot \,,\alpha,c)$ is bounded from above, $E(\alpha, G, c)$ is finite.
    Conversely, as in the proof of Lemma \ref{lemmaq}, assume by contradiction that $\alpha \ge \sigma_1(G)$; in particular $\alpha>0$.
    Let $u_1$ be a negative convex eigenfunction corresponding to the eigenvalue $\sigma_1(G)$, and consider the test function $v = k u_1$, $k>0$.
    Evaluating the functional at $v$, since $-3c\alpha\ge0$, we obtain
    \begin{align*}
         E_G(v,\alpha,c) &= k^3\left[-\int_{G} (-u_1) \det D^2u_1\,dx + \alpha \int_{G} (-u_1)^3\,dx \right] \\
         &\quad+ 3k(1+\alpha c^2)\int_{G} (-u_1)\,dx -3c \alpha k^2\int_G (-u_1)^2 \,dx \\
         & \ge3k(1+\alpha c^2)\int_{G} (-u_1)\,dx \longrightarrow +\infty, \quad \text{ as } k \to +\infty,
    \end{align*}
    that is a contradiction.
\end{proof}

\begin{lemma}
    $E(\alpha,\cdot,c)$ is a positive functional.
\end{lemma}
\begin{proof}
    Since
    \[
        E(\alpha,G,c) = \int_G (-Z)\big[2+ \alpha c (2c+Z) \big]\,dx,
    \]
    it is sufficient to show that the function
    $f(t)=(-t)[2+\alpha c(2c+t)]$ is positive for every $t$ in the range of $Z$. If $\alpha \ge 0$, then $\alpha c(2c+t)\ge0$ for $t\le0$, and $f(t) > 0$ for $t<0$. If $\alpha<0$, we recall that $0 \le -Z \le c+ \frac{1}{\sqrt{-\alpha}}$, so that, for $t$ in the range of $Z$,
    \begin{equation}
    \label{t+c}
        t+c \ge -\frac{1}{\sqrt{-\alpha}},
    \end{equation}
    and, by assumption,
    \begin{equation}
    \label{c}
        c > -\frac{1}{\sqrt{-\alpha}}.
    \end{equation}
    Since $\alpha c\ge0$, using \eqref{t+c} and \eqref{c} it follows that
    \begin{align*}
        2+\alpha c(2c+t) & \ge 2 + \alpha c \left[ c-\frac{1}{\sqrt{-\alpha}}\right] \ge 2(1 + \sqrt{-\alpha}\,c)>0.
    \end{align*}
\end{proof}

\begin{lemma}\label{lem:E monotone}
    The functional $E(\alpha,\cdot\,,c)$ is monotone with respect to domain inclusion in the following sense:
    \begin{enumerate}
    \item if $\alpha\le0$ and $G_1\subset G_2$, then $E(\alpha,G_1,c)\le E(\alpha,G_2,c)$;
    \item for every $\alpha$, if $B_r\subset B_s$ are disks centered at the origin, then $E(\alpha,B_r,c)\le E(\alpha,B_s,c)$.
    \end{enumerate}
\end{lemma}
\begin{proof}
    (1) Let $v_1 \in \Phi_0(G_1)$ and $v_2 \in \Phi_0(G_2)$ be the solutions of \eqref{problema traslato} in $G_1$ and $G_2$, respectively. Since $v_2 \le 0$ on $\partial G_1$ and, for $\alpha\le0$, the right-hand side of \eqref{problema traslato} is nondecreasing in $Z$, the comparison principle gives $v_2 \le v_1$ in $G_1$. Setting $v_1=0$ in $G_2 \setminus G_1$, we obtain $v_2 \le v_1$ in $G_2$. We now consider the function $f(t)=(-t)[2+\alpha c(2c+t)]$, $t \le0$. We have $f'(t)=-2-2\alpha c(c+t)$ and, by \eqref{t+c} and \eqref{c}, $-2\alpha c(c+t)\le2\sqrt{-\alpha}(-c)<2$; hence $f$ is decreasing. Since $f(0)=0$, we have
    \[
        E(\alpha,G_1,c) = \int_{G_1} f(v_1) \,dx = \int_{G_2} f(v_1) \,dx \le \int_{G_2} f(v_2) \,dx = E(\alpha,G_2,c).
    \]

    (2) We use a dilation. Let $\lambda=s/r>1$, let $Z_r$ be the solution of \eqref{problema traslato} in $B_r$ and set $u(x)=Z_r(x/\lambda)$, $x\in B_s$. Then
    \[
    E_{B_s}(u,\alpha,c)=-\lambda^{-2}\int_{B_r}(-Z_r)\det D^2Z_r\,dy+3\lambda^2\int_{B_r}G_c(Z_r)\,dy\ \ge\ E(\alpha,B_r,c),
    \]
    because $G_c(Z_r)\ge0$, the integrand $g_c$ being nonnegative between $Z_r$ and $0$. Theorem \ref{max per E} (or the convention $E=+\infty$ if $\alpha\ge\sigma_1(B_s)$) gives the claim.
\end{proof}

\medskip
\noindent
From now on, $\alpha<\sigma_1(\Omega)$ is non-degenerate both for $\Omega$ and for $B_{R(\alpha)}$, in the sense of Remark \ref{rem:degenerate}; in particular, $U_\alpha$ and $V_\alpha$ are smooth and strictly convex, and $1+\alpha U_\alpha^2>0$, $1+\alpha V_\alpha^2>0$.

Consider the partial domain $\dom_c = \{ x \in \dom : U_\alpha(x) < c\}$, where $c \in (m_\alpha,0]$ and $m_\alpha=\displaystyle \min_\dom U_\alpha$. Since $\nabla U_\alpha\neq0$ outside the minimum point, $\Omega_c$ is a smooth, uniformly convex domain. The function $\varphi_\alpha=U_\alpha-c$ solves problem \eqref{problema traslato} in $\dom_c$ and, by Theorem \ref{max per E}, gives the maximum value $E(\alpha,\dom_c,c)$ of $E_{\dom_c}(\cdot\,,\alpha,c)$. In particular,
\[
    E(\alpha,\dom_c,c) = \int_{\dom_c} (-\varphi_\alpha)\big[2 + \alpha c(\varphi_\alpha+2c) \big]\,dx.
\]
Similarly, for $c \in (M_\alpha, 0]$, with $M_\alpha = \displaystyle \min_{B_{R(\alpha)}}V_\alpha$, the function $\psi_\alpha=V_\alpha-c$ solves \eqref{problema traslato} in $B_{R(\alpha)}^c = \{x \in B_{R(\alpha)} : V_\alpha(x) < c\}$ and
\[
    E(\alpha,B_{R(\alpha)}^c,c) = \int_{B_{R(\alpha)}^c} (-\psi_\alpha)\big[2 + \alpha c(\psi_\alpha+2c) \big]\,dx.
\]
For $c\le m_\alpha$ (respectively $c\le M_\alpha$) the set $\Omega_c$ (respectively $B^c_{R(\alpha)}$) is empty, and we set $E=0$.

\begin{remark} \label{differenza delle E}
    Let $c \in (m_\alpha,0]$. By using the definition of $\varphi_\alpha$, applying the coarea formula, and integrating by parts, the following identity holds
    \[
        E(\alpha, \dom_c,c) = 2 \int_{m_\alpha}^c (1+ \alpha ct)\,\mu_{U_\alpha}(t)\,dt.
    \]
    We explicitly point out that the weight $1+\alpha ct$ is positive for every $c,t \in [m_\alpha,0]$. Indeed, if $\alpha\ge 0$, clearly $1+\alpha ct >0$, while, if $\alpha<0$, since $c,t\ge m_\alpha$, then
    \[
        1+\alpha ct \ge 1+\alpha m_\alpha^2 >0
    \]
    by non-degeneracy. Similarly, if $c \in (M_\alpha,0]$, we have
    \[
        E(\alpha, B_{R(\alpha)}^c,c) = 2 \int_{M_\alpha}^c (1+ \alpha ct)\,\mu_{V_\alpha}(t)\,dt.
    \]
    Setting $L_\alpha = \min\{m_\alpha, M_\alpha\}$ and $\delta(t) = \mu_{U_\alpha}(t) - \mu_{V_\alpha}(t)$, $t \in [L_\alpha, 0]$, we get, for every $c\in[L_\alpha,0]$,
    \[
        E(\alpha, \dom_c,c) - E(\alpha, B_{R(\alpha)}^c,c) = 2\int_{L_\alpha}^c (1 + \alpha ct)\,\delta(t)\,dt.
    \]
    Moreover $1+\alpha L_\alpha^2>0$, so that Lemma \ref{lemmino} can be applied with $L=L_\alpha$.
\end{remark}

\begin{remark} \label{E scende sotto desimmetrizzazione}
    Let $c \in (m_\alpha,0]$ and let $\Omega_c^\sharp$ be the disk, centered at the origin, having the same measure as $\dom_c$. Then
    \[
        E(\alpha, \dom_c,c) \ge E(\alpha, \Omega_c^\sharp,c),
    \]
    that is, $E(\alpha,\,\cdot \,,c)$ is minimized by disks among all domains of fixed measure. Indeed, let $Z_{\Omega_c^\sharp}$ be the (radial) solution of \eqref{problema traslato} in $\Omega_c^\sharp$ and let $Z_{\Omega_c}$ be the function obtained from $Z_{\Omega_c^\sharp}$ through Lemma \ref{lem:desym}, and let $\{Z_k\}\subset\Phi_0(\Omega_c)$ be the sequence given by Lemma \ref{lem:approx desym}. By Theorem \ref{max per E}, Lemma \ref{lem:approx desym}, \eqref{RPS MA} and the equimeasurability of $Z_{\Omega_c^\sharp}$ and $Z_{\Omega_c}$,
\[
E(\alpha,\Omega_c,c)\ge\lim_{k\to\infty}E_{\Omega_c}(Z_k,\alpha,c)=E_{\Omega_c}(Z_{\Omega_c},\alpha,c)\ge E_{\Omega_c^\sharp}(Z_{\Omega_c^\sharp},\alpha,c)=E(\alpha,\Omega_c^\sharp,c).
\]
\end{remark}

\begin{remark}\label{rem:zero mean}
    Since $B_{R(\alpha)}$ is the disk, centered at the origin, such that $Q(\alpha, \dom) = Q(\alpha, B_{R(\alpha)})$, $\delta$ has zero mean in $[L_\alpha, 0]$. Namely
    \[
        \int_{L_\alpha}^0 \delta(t)\,dt = \int_{m_\alpha}^0 \mu_{U_\alpha}(t)\,dt - \int_{M_\alpha}^0 \mu_{V_\alpha}(t)\,dt = \int_\Omega (-U_\alpha) \,dx - \int_{B_{R(\alpha)}} (-V_\alpha) \, dx= 0.
    \]
    Moreover, since the level sets of $U_\alpha$ and $V_\alpha$ have zero measure, $\delta$ is continuous in $[L_\alpha,0]$.
\end{remark}

\begin{lemma} \label{uno piu alpha c t}
Let $\delta(t) = \mu_{U_\alpha}(t) - \mu_{V_\alpha}(t)$ for $t \in [L_\alpha, 0]$. For every $c \in [L_\alpha, 0]$ such that $\delta(c) \ge 0$, we have
\[
    \int_{L_\alpha}^c \delta(t)(1 + \alpha c t)\,dt \ge 0.
\]
\end{lemma}

\begin{proof}
For $c=0$ the integral vanishes by Remark \ref{rem:zero mean}. Let $c<0$; we distinguish three cases.

\medskip
\noindent\textbf{1)} $c \le m_\alpha$. Then $\mu_{U_\alpha}(t) = 0$ for all $t \le c$, and $\delta(c)\ge0$ gives $\mu_{V_\alpha}(c)=0$, hence $\mu_{V_\alpha}(t)=0$ for all $t\le c$. Therefore the integral vanishes.

\medskip
\noindent\textbf{2)} $m_\alpha < c \le M_\alpha$. Then $B^c_{R(\alpha)}=\emptyset$ and, by Remark \ref{differenza delle E}, the integral equals $\frac12E(\alpha,\Omega_c,c)\ge0$.

\medskip
\noindent\textbf{3)} $c>\max\{m_\alpha,M_\alpha\}$. The condition $\delta(c) \ge 0$ means $|\Omega_c| \ge |B_{R(\alpha)}^c|$. Let $\Omega_c^\sharp$ be the disk centered at the origin with the same measure as $\Omega_c$; then $B_{R(\alpha)}^c\subseteq \Omega_c^\sharp$, both being disks centered at the origin. By Remark \ref{E scende sotto desimmetrizzazione} and item (2) of Lemma \ref{lem:E monotone},
\[
    E(\alpha, \Omega_c, c) \ge E(\alpha, \Omega_c^\sharp, c) \ge E(\alpha, B_{R(\alpha)}^c, c),
\]
and Remark \ref{differenza delle E} gives the claim.
\end{proof}

\begin{remark}\label{rem:minima}
We do not know a priori which of the two minima $m_\alpha=\min_\Omega U_\alpha$ and $M_\alpha=\min_{B_{R(\alpha)}}V_\alpha$ is the smaller one, and the proof of Lemma \ref{uno piu alpha c t} does not need this information. Indeed, for $c<0$ the three cases considered there cover all possible positions of $c$ with respect to $m_\alpha$ and $M_\alpha$, whatever their order is: either $c\le m_\alpha$ (case 1), or $c>m_\alpha$ and $c\le M_\alpha$ (case 2), or $c>m_\alpha$ and $c>M_\alpha$ (case 3). Case 2 is empty if $M_\alpha\le m_\alpha$. In case 1, if $M_\alpha<c\le m_\alpha$, then $\delta(c)=-\mu_{V_\alpha}(c)<0$, so that the assumption $\delta(c)\ge0$ is never satisfied, and only the levels $c\le\min\{m_\alpha,M_\alpha\}$ actually occur.
\end{remark}

As a consequence of Lemma \ref{uno piu alpha c t}, we have the following 
\begin{corollary}\label{cor:minima}
With the same notation as in Lemma \ref{uno piu alpha c t}, it holds
\[
m_\alpha\le M_\alpha,\qquad\text{that is}\qquad \|U_\alpha\|_{L^\infty(\Omega)}\ \ge\ \|V_\alpha\|_{L^\infty(B_{R(\alpha)})}.
\]
\end{corollary}
\begin{proof}
Assume by contradiction that $m_\alpha>M_\alpha$. Then $L_\alpha=M_\alpha$ and $\delta=-\mu_{V_\alpha}<0$ in $(M_\alpha,m_\alpha)$. Since $\delta$ has zero mean in $[L_\alpha,0]$ (see Remark \ref{rem:zero mean}) and is negative on a set of positive measure, it is positive somewhere, so that
\[
c'=\inf\{t\in[L_\alpha,0]:\delta(t)>0\}
\]
is well defined, and $c'\ge m_\alpha$. By continuity, $\delta(c')=0$ and $\delta\le0$ in $[L_\alpha,c']$. Lemma \ref{uno piu alpha c t} gives
\[
\int_{L_\alpha}^{c'}\delta(t)\,(1+\alpha c't)\,dt\ \ge0 .
\]
Since $1+\alpha c't>0$ for $t\in[L_\alpha,c']$ (see Remark \ref{differenza delle E}) and $\delta\le0$ there, we get $\delta\equiv0$ in $[L_\alpha,c']$, which contradicts $\delta<0$ in $(M_\alpha,m_\alpha)$. 
\end{proof}

\begin{remark}
We observe that equality $m_\alpha=M_\alpha$ holds, for instance, when $\Omega$ is an ellipse. 

\noindent We also point out that the argument used above uses neither the analyticity of $\partial\Omega$ nor the finiteness of the sign changes of $\delta$.
\end{remark}


\section{Main Results}\label{sec:main}

In Subsection \ref{sec:analytic} we assume, in addition, that $\partial\Omega$ is analytic; this assumption is removed in Subsection \ref{sec:no analytic}. Throughout this section, negative values of $\alpha$ are considered only in the non-degenerate regime.

\subsection{The case of analytic boundary}\label{sec:analytic}

\begin{proposition}\label{prop:sign changes}
Let $\alpha<\sigma_1(\Omega)$ be non-degenerate for $\Omega$ and for $B_{R(\alpha)}$. Then $\delta=\mu_{U_\alpha}-\mu_{V_\alpha}$ changes sign only finitely many times in $[L_\alpha,0]$.
\end{proposition}

\begin{proof}
Since $\alpha$ is non-degenerate, $U_\alpha$ solves the uniformly elliptic equation $\det D^2U_\alpha=1+\alpha U_\alpha^2$, whose right-hand side is an analytic function of $U_\alpha$, in a domain with analytic boundary and with zero boundary condition. Hence $U_\alpha$ is analytic up to $\partial\Omega$ \cite[Part II]{Morrey}, and it extends to an analytic function, still denoted by $U_\alpha$, in an open neighbourhood $N$ of $\overline\Omega$. Moreover, since $\det D^2U_\alpha>0$, $U_\alpha$ is strictly convex, and its only critical point in $\overline\Omega$ is the minimum point $x_0$, at which $D^2U_\alpha(x_0)$ is positive definite. Shrinking $N$ if necessary, we may assume that $\nabla U_\alpha\neq0$ in $N\setminus\{x_0\}$.

Now, let us consider the analytic vector field $X=\nabla U_\alpha/|\nabla U_\alpha|^2$ in $N\setminus\{x_0\}$, and let $\Phi_\tau$ be its flow. Since $\frac{d}{d\tau}U_\alpha(\Phi_\tau(x))=\nabla U_\alpha\cdot X=1$, the flow maps the level curve $\{U_\alpha=t_0\}$ onto the level curve $\{U_\alpha=t_0+\tau\}$. Fix $t_0\in(m_\alpha,0)$, and let $\theta\mapsto\gamma(\theta)$, $\theta\in[0,2\pi]$, be an analytic parametrization of the closed curve $\{U_\alpha=t_0\}$. The map
\[
(\tau,\theta)\longmapsto\Phi_{\tau-t_0}\big(\gamma(\theta)\big)
\]
is an analytic diffeomorphism from $(m_\alpha,\varepsilon)\times[0,2\pi)$ onto the region $\{m_\alpha<U_\alpha<\varepsilon\}$, for some $\varepsilon>0$, and its Jacobian $J(\tau,\theta)$ is analytic and does not vanish. Therefore, for $t\in(m_\alpha,\varepsilon)$,
\[
\mu_{U_\alpha}(t)=\mu_{U_\alpha}(t_0)+\int_{t_0}^t\int_0^{2\pi}|J(\tau,\theta)|\,d\theta\,d\tau ,
\]
which is an analytic function of $t$, since the inner integral is analytic in $\tau$. Hence $\mu_{U_\alpha}$ is analytic in $(m_\alpha,\varepsilon)$; in particular, it is analytic up to $t=0$, where $\{U_\alpha<0\}=\Omega$.

In order to understand the analyticity of $\mu_{U_\alpha}$ close to $m_\alpha$, we can use the analytic Morse lemma. Then, there is an analytic change of coordinates $x=\Psi(y)$, defined for $|y|<r_0$, with $\Psi(0)=x_0$, such that $U_\alpha(\Psi(y))=m_\alpha+|y|^2$. For $0<\sigma<r_0^2$ the set $\{U_\alpha<m_\alpha+\sigma\}$ is contained in the image of $\Psi$, so that
\[
\mu_{U_\alpha}(m_\alpha+\sigma)=\int_{\{|y|^2<\sigma\}}J_\Psi(y)\,dy ,\qquad J_\Psi=|\det D\Psi| .
\]
The Jacobian $J_\Psi$ is analytic and positive; expanding it as a power series $J_\Psi(y)=\sum_\beta a_\beta\,y^\beta$, which converges for $|y|<r_0$, and integrating term by term on the disk $\{|y|<\sqrt\sigma\}$, the monomials in which some exponent is odd give zero, while a monomial of degree $2k$ gives a multiple of $\sigma^{k+1}$. Hence
\[
\mu_{U_\alpha}(m_\alpha+\sigma)=\sum_{k\ge0}b_k\,\sigma^{k+1},\qquad 0\le\sigma<r_0^2,
\]
with a power series converging for $|\sigma|<r_0^2$. Thus $\mu_{U_\alpha}$ is analytic at $t=m_\alpha$ as well, hence $\mu_{U_\alpha}$ is analytic on $[m_\alpha,0]$.

The same arguments apply to $V_\alpha$, which is radial and analytic up to $\partial B_{R(\alpha)}$, so that $\mu_{V_\alpha}$ is analytic on $[M_\alpha,0]$.

Finally, coming back to  the function $\delta$, we can conclude by splitting the interval $[L_\alpha,0]=[L_\alpha, \max\{m_\alpha,M_\alpha\}]\cup[\max\{m_\alpha,M_\alpha\},0]$.
On $[\max\{m_\alpha,M_\alpha\},0]$ the function $\delta=\mu_{U_\alpha}-\mu_{V_\alpha}$ is analytic. Hence either $\delta\equiv0$ there, or $\delta$ has finitely many zeros there; in both cases $\delta$ changes sign only finitely many times in $[\max\{m_\alpha,M_\alpha\},0]$.
On $[L_\alpha,\max\{m_\alpha,M_\alpha\}]$ one of the two distribution functions vanishes: if $m_\alpha\le M_\alpha$, then $\mu_{V_\alpha}=0$ and $\delta=\mu_{U_\alpha}\ge0$ there; if $M_\alpha<m_\alpha$, then $\mu_{U_\alpha}=0$ and $\delta=-\mu_{V_\alpha}\le0$ there. Hence $\delta$ has constant sign in $[L_\alpha,\max\{m_\alpha,M_\alpha\}]$.

Therefore $\delta$ changes sign only finitely many times in $[L_\alpha,0]$.
\end{proof}
\begin{remark}\label{rem:analyticity degenerate}
The non-degeneracy of $\alpha$ is essential in Proposition \ref{prop:sign changes}, and the analyticity of $\partial\Omega$ alone does not suffice. If $U_\alpha$ has a flat bottom, then $U_\alpha$ is constant on a set of positive measure without being constant, so that it is not analytic in $\Omega$: the equation is no longer uniformly elliptic where $1+\alpha U_\alpha^2=0$, and Morrey's theorem does not apply. Moreover $\mu_{U_\alpha}$ jumps at $m_\alpha$. Therefore the degenerate regime is not covered by Theorem \ref{monotonia del raggio}, nor by the main results of this section.
\end{remark}

\begin{theorem} \label{monotonia del raggio}
    Let $I\subset(-\infty,\sigma_1(\Omega))$ be an interval such that every $\alpha\in I$ is non-degenerate for $\Omega$ and for $B_{R(\alpha)}$. Then $R(\alpha)$ is a nondecreasing function of $\alpha\in I$. In particular, $R$ is nondecreasing on $[0,\autov)$.
\end{theorem}

\begin{proof}
    Let $U_\alpha$ and $V_\alpha$ be the solutions of \eqref{Problem} in $\Omega$ and $B_{R(\alpha)}$, respectively. Differentiating the identity $Q(\alpha, \Omega) = \mathcal{Q}(\alpha, R(\alpha))$ with respect to $\alpha$, we obtain
    \[
    \frac{d Q(\alpha, \Omega)}{d \alpha} = \frac{\partial}{\partial \alpha} \mathcal{Q}(\alpha, R(\alpha)) + \frac{\partial }{\partial R}\mathcal{Q}(\alpha, R(\alpha))\, R'(\alpha),
    \]
    and hence, by Lemma \ref{lem:derivative},
    \begin{equation} \label{relazione norme L3}
    \frac{\partial }{\partial R}\mathcal{Q}(\alpha, R(\alpha))\, R'(\alpha) = \int_\Omega (-U_\alpha)^3 \, dx - \int_{B_{R(\alpha)}} (-V_\alpha)^3 \, dx.
    \end{equation}
    By \eqref{dQdR}, $\frac{\partial}{\partial R}\mathcal{Q}(\alpha, R(\alpha)) > 0$, so that the sign of $R'(\alpha)$ is the sign of the right-hand side of \eqref{relazione norme L3}. By Cavalieri's principle,
    \[
        \int_\Omega (-U_\alpha)^3 \, dx = 3\int_{m_\alpha}^0 t^2\,\mu_{U_\alpha}(t)\,dt,\qquad \int_{B_{R(\alpha)}} (-V_\alpha)^3 \, dx = 3\int_{M_\alpha}^0 t^2\,\mu_{V_\alpha}(t)\,dt,
    \]
    so that
    \begin{equation} \label{delta}
        \int_\Omega (-U_\alpha)^3 \, dx - \int_{B_{R(\alpha)}} (-V_\alpha)^3 \, dx = 3 \int_{L_\alpha}^0 t^2\, \delta(t) \, dt.
    \end{equation}
    We now apply Lemma \ref{lemmino} to $\delta$ with $L=L_\alpha$. By Remark \ref{differenza delle E}, $1+\alpha L_\alpha^2>0$. By Remark \ref{rem:zero mean}, $\delta$ is continuous and has zero mean. By Proposition \ref{prop:sign changes}, there are points $L_\alpha=a_N<\dots<a_0=0$ such that $\delta$ has constant, alternate sign on the intervals $[a_j,a_{j-1}]$. If $\delta\ge0$ in $[a_j,a_{j-1}]$, then $\delta(a_j)\ge0$, and Lemma \ref{uno piu alpha c t} gives $\int_{L_\alpha}^{a_j}\delta(t)(1+\alpha a_jt)\,dt\ge0$. Therefore Lemma \ref{lemmino} yields
    \[
        \int_{L_\alpha}^0 t^2\, \delta(t) \, dt \ge 0,
    \]
    that is $R'(\alpha)\ge0$ for every $\alpha\in I$. Since every $\alpha\ge0$ is non-degenerate, the last statement follows.
\end{proof}

\noindent
We are now in a position to state and prove the main result of this paper.
\begin{theorem}[Kohler-Jobin inequality] \label{thm: kohler jobin for MA}
    Let $\alpha<\sigma_1(\Omega)$ be such that every $\beta\in[\alpha,\sigma_1(\Omega))$ is non-degenerate for $\Omega$ and for $B_{R(\beta)}$ (for instance, any $\alpha\ge0$), and let $B_{R(\alpha)}$ be the disk such that $Q(\alpha, \Omega) = Q(\alpha, B_{R(\alpha)})$. Then
    \[
        \sigma_1(\Omega) \leq \sigma_1(B_{R(\alpha)})\le\sigma_1(\Omega^\sharp).
    \]
    In particular, for $\alpha=0$: among the convex domains satisfying the standing assumptions, with analytic boundary and prescribed torsional rigidity, disks maximize the Monge--Amp\`ere eigenvalue.
\end{theorem}

\begin{proof}
    The second inequality follows from Remark \ref{delta(0) negativo}, since $\Omega^\sharp\subseteq B_{R(\alpha)}$ and $\sigma_1$ is decreasing with respect to inclusion. Let us prove the first one.

    For $\beta\in[\max\{\alpha,0\},\sigma_1(\Omega))$, since $Q(\beta, B_{R(\beta)}) = Q(\beta, \Omega) < +\infty$, the parameter $\beta$ must be strictly less than the first eigenvalue of the disk $B_{R(\beta)}$, namely $\beta < \sigma_1(B_{R(\beta)}) = \sigma_1(B_1)/R(\beta)^4$. Hence, for $\beta>0$,
    \begin{equation*}
        R(\beta) < \left( \frac{\sigma_1(B_1)}{\beta} \right)^{\frac{1}{4}}.
    \end{equation*}
    By Theorem \ref{monotonia del raggio}, $R$ is nondecreasing on $[\alpha,\sigma_1(\Omega))$; hence the limit
    \begin{equation*}
        \ell = \lim_{\beta \to (\sigma_1(\Omega))^-} R(\beta) \le \left( \frac{\sigma_1(B_1)}{\sigma_1(\Omega)} \right)^{\frac{1}{4}}=:R_\sigma
    \end{equation*}
    exists, where $B_{R_\sigma}$ is the disk with $\sigma_1(B_{R_\sigma})=\sigma_1(\Omega)$. Suppose, by contradiction, that $\ell<R_\sigma$. Then $\sigma_1(\Omega)<\sigma_1(B_\ell)$ and, since $\mathcal{Q}(\beta,\cdot)$ is increasing and $\mathcal{Q}(\cdot\,,\ell)$ is continuous up to $\beta=\sigma_1(\Omega)$,
    \begin{equation*}
        \lim_{\beta \to (\sigma_1(\Omega))^-} Q(\beta, \Omega) = \lim_{\beta \to (\sigma_1(\Omega))^-} \mathcal{Q}(\beta, R(\beta)) \le \mathcal{Q}\big(\sigma_1(\Omega),\ell\big)< +\infty,
    \end{equation*}
    which contradicts item (1) of Remark \ref{remark}. Therefore $\ell=R_\sigma$ and, by the monotonicity of $R$, $R(\alpha) \leq R_\sigma$. This implies
    \begin{equation*}
        \sigma_1(B_{R(\alpha)}) \geq \sigma_1(B_{R_\sigma}) = \sigma_1(\Omega).
    \end{equation*}
    Finally, for $\alpha=0$ we have $Q(0,\Omega)=2\sqrt{T(\Omega)}$, so that $B_{R(0)}$ is the disk with the same torsional rigidity as $\Omega$.
\end{proof}

\subsection{Removing the analyticity of $\partial\Omega$}\label{sec:no analytic}

The analyticity of $\partial\Omega$ has been used only in Proposition \ref{prop:sign changes}. In this subsection we remove it by approximating $\Omega$ with domains having analytic boundary. Throughout this subsection, for $\lambda>0$ we denote $\lambda\Omega=\{\lambda x:x\in\Omega\}$; by scaling,
\begin{equation}\label{scaling general}
\sigma_1(\lambda\Omega)=\frac{\sigma_1(\Omega)}{\lambda^4},\qquad Q(\alpha,\lambda\Omega)=\lambda^4\,Q(\alpha\lambda^4,\Omega),
\end{equation}
since $Z(x)=\lambda^{-2}U(\lambda x)$ solves \eqref{Problem} in $\Omega$ with parameter $\alpha\lambda^4$ whenever $U$ solves \eqref{Problem} in $\lambda\Omega$. The following approximation result is classical.
\begin{lemma}\label{lem:analytic approx}
Let $\Omega$ satisfy the standing assumptions, and assume that $0\in\Omega$. There exists a sequence $\{\Omega_k\}$ of bounded, uniformly convex domains with analytic boundary such that
\[
\lambda_k^-\,\Omega\subseteq\Omega_k\subseteq\lambda_k^+\,\Omega,\qquad \lambda_k^\pm\to1 .
\]
\end{lemma}

\begin{proof}
Denoting by $h_\Omega$ the support function of $\Omega$, by \cite{Schneider84} (see also \cite[Section~3.4]{SchneiderBook}), there exists a sequence of convex bodies $\overline{\Omega_k}$ whose support functions $h_k$ are algebraic and whose radii of curvature $h_k+h_k''$ are everywhere positive, such that $\eta_k:=\|h_k-h_\Omega\|_\infty\to0$. In particular, $\partial\Omega_k$ is an analytic curve with positive curvature. If $B_r\subseteq\Omega$, then $h_\Omega\ge r$, so that
\[
\Big(1-\frac{\eta_k}{r}\Big)h_\Omega\le h_k\le\Big(1+\frac{\eta_k}{r}\Big)h_\Omega,
\]
and the claim follows with $\lambda_k^\pm=1\pm\eta_k/r$, since inclusions between convex bodies are equivalent to the pointwise order of their support functions.
\end{proof}

\begin{lemma}\label{lem:convergence}
Let $\Omega$ and $\Omega_k$ be as in Lemma \ref{lem:analytic approx}, and let $R_k(\alpha)$ be the radius of the disk with $Q(\alpha,B_{R_k(\alpha)})=Q(\alpha,\Omega_k)$. Then $\sigma_1(\Omega_k)\to\sigma_1(\Omega)$ and, for every $\alpha\in[0,\sigma_1(\Omega))$,
\[
Q(\alpha,\Omega_k)\to Q(\alpha,\Omega),\qquad R_k(\alpha)\to R(\alpha).
\]
\end{lemma}

\begin{proof}
By the monotonicity of $\sigma_1$ with respect to inclusion and by \eqref{scaling general},
\[
(\lambda_k^+)^{-4}\sigma_1(\Omega)\ \le\ \sigma_1(\Omega_k)\ \le\ (\lambda_k^-)^{-4}\sigma_1(\Omega),
\]
so that $\sigma_1(\Omega_k)\to\sigma_1(\Omega)$. Let $0\le\alpha<\sigma_1(\Omega)$. For $k$ large we have $\alpha(\lambda_k^+)^4<\sigma_1(\Omega)$, and item (1) of Lemma \ref{positivita e crescenza rispetto a Omega di Q(a,Omega)} together with \eqref{scaling general} gives
\[
(\lambda_k^-)^4\,Q\big(\alpha(\lambda_k^-)^4,\Omega\big)\ \le\ Q(\alpha,\Omega_k)\ \le\ (\lambda_k^+)^4\,Q\big(\alpha(\lambda_k^+)^4,\Omega\big).
\]
By Lemma \ref{lem:continuity}, both bounds converge to $Q(\alpha,\Omega)$. Finally, $\mathcal{Q}(\alpha,\cdot)$ is continuous and strictly increasing by \eqref{dQdR}, hence it has a continuous inverse, and $R_k(\alpha)\to R(\alpha)$.
\end{proof}

\begin{theorem}\label{thm:no analyticity}
Let $\Omega$ satisfy the standing assumptions, without assuming that $\partial\Omega$ is analytic. Then $R(\alpha)$ is nondecreasing on $[0,\sigma_1(\Omega))$, and for every $\alpha\in[0,\sigma_1(\Omega))$
\[
\sigma_1(\Omega)\ \le\ \sigma_1(B_{R(\alpha)})\ \le\ \sigma_1(\Omega^\sharp).
\]
\end{theorem}

\begin{proof}
Up to a translation, $0\in\Omega$; let $\Omega_k$ be as in Lemma \ref{lem:analytic approx}. Let $0\le\alpha<\beta<\sigma_1(\Omega)$. By Lemma \ref{lem:convergence}, $\beta<\sigma_1(\Omega_k)$ for $k$ large, and Theorem \ref{monotonia del raggio}, applied to $\Omega_k$ with $I=[0,\sigma_1(\Omega_k))$, gives $R_k(\alpha)\le R_k(\beta)$. Letting $k\to\infty$ and using Lemma \ref{lem:convergence}, we obtain $R(\alpha)\le R(\beta)$. The inequalities follow as in the proof of Theorem \ref{thm: kohler jobin for MA}, which uses only the monotonicity of $R$ on $[\alpha,\sigma_1(\Omega))$, item (1) of Remark \ref{remark} and Remark \ref{delta(0) negativo}.
\end{proof}

\begin{remark}
(1) The same argument applies on a compact interval $I$ of negative values of $\alpha$, provided the non-degeneracy condition of Remark \ref{rem:degenerate} holds strictly on $I$ for $\Omega$ and for the comparison disks. The inclusion monotonicity of $Q$ is still item (1) of Lemma \ref{positivita e crescenza rispetto a Omega di Q(a,Omega)}, and the strict non-degeneracy passes to $\Omega_k$ for $k$ large, by uniform convergence.

(2) Any bounded convex domain $\Omega$ can be approximated in the same way by domains satisfying the standing assumptions, for instance $\{x:\dist(x,\Omega)<1/k\}$ followed by a smoothing of the support function. Since the eigenvalue and the solutions of \eqref{Problem} are well defined, in the Aleksandrov sense, on general bounded convex domains \cite{L, Le18}, the inequalities of Theorem \ref{thm:no analyticity} extend to every bounded convex domain of the plane, once $Q(\alpha,\Omega)$ is defined as $2\int_\Omega(-U_\alpha)\,dx$. We do not pursue the details here.
\end{remark}

\subsection{Equality cases}\label{sec:equality}

\begin{theorem}\label{thm:rigidity}
Let $\Omega$ satisfy the standing assumptions.
\begin{enumerate}
\item Let $\alpha<\sigma_1(\Omega)$ be non-degenerate for $\Omega^\sharp$ (for instance, $\alpha\ge0$). Then $Q(\alpha,\Omega)=Q(\alpha,\Omega^\sharp)$, that is $\sigma_1(B_{R(\alpha)})=\sigma_1(\Omega^\sharp)$, if and only if $\Omega$ is an ellipse.
\item $\sigma_1(\Omega)=\sigma_1(B_{R(0)})$ if and only if $\Omega$ is an ellipse. In other words, equality holds in the Kohler-Jobin inequality for the Monge--Amp\`ere eigenvalue only for ellipses.
\item If $\partial\Omega$ is analytic and $\alpha\in[0,\sigma_1(\Omega))$, then $\sigma_1(\Omega)=\sigma_1(B_{R(\alpha)})$ if and only if $\Omega$ is an ellipse.
\end{enumerate}
\end{theorem}

\begin{proof}
If $\Omega$ is an ellipse, there is an affine map $x\mapsto Ax+b$ with $\det A=1$ mapping $\Omega^\sharp$ onto $\Omega$. Since $\det D^2(u\circ A^{-1})=(\det D^2u)\circ A^{-1}$, problem \eqref{Problem} and the eigenvalue problem are invariant under this map, so that $Q(\alpha,\Omega)=Q(\alpha,\Omega^\sharp)$, $R(\alpha)$ is the radius of $\Omega^\sharp$ for every $\alpha$, and $\sigma_1(\Omega)=\sigma_1(\Omega^\sharp)$. Hence all the equalities hold. We prove the converse implications.

(1) Since $Q(\alpha,\cdot)$ is strictly increasing on disks, $\sigma_1(B_{R(\alpha)})=\sigma_1(\Omega^\sharp)$ if and only if $B_{R(\alpha)}=\Omega^\sharp$, that is $Q(\alpha,\Omega)=Q(\alpha,\Omega^\sharp)$. Let $V$ be the solution of \eqref{Problem} in $\Omega^\sharp$, which belongs to $C^\infty(\overline{\Omega^\sharp})$ by non-degeneracy, let $V_\Omega$ be the function given by Lemma \ref{lem:desym} and let $\{u_k\}\subset\Phi_0(\Omega)$ be the sequence given by Lemma \ref{lem:approx desym}. By Theorem \ref{thm:max}, $Q(\alpha,\Omega)\ge Q_\Omega(u_k;\alpha)$ for every $k$, and, letting $k\to\infty$, by Lemma \ref{lem:approx desym}, the equimeasurability of $V$ and $V_\Omega$ and \eqref{RPS MA},
\[
Q(\alpha,\Omega)\ \ge\ Q_\Omega(V_\Omega;\alpha)\ =\ Q_{\Omega^\sharp}(V;\alpha)+\int_{\Omega^\sharp}(-V)\det D^2V\,dx-\int_\Omega(-V_\Omega)\det D^2V_\Omega\,dx\ \ge\ Q(\alpha,\Omega^\sharp).
\]
If $Q(\alpha,\Omega)=Q(\alpha,\Omega^\sharp)$, equality holds in \eqref{RPS MA}, and $\Omega$ is an ellipse by Proposition \ref{prop:RPS}.

(3) Assume $\sigma_1(\Omega)=\sigma_1(B_{R(\alpha)})$, that is $R(\alpha)=R_\sigma$. In the proof of Theorem \ref{thm: kohler jobin for MA} we have shown that $R(\beta)\le R_\sigma$ for every $\beta\in[\alpha,\sigma_1(\Omega))$; since $R$ is nondecreasing, $R\equiv R_\sigma$ in $[\alpha,\sigma_1(\Omega))$, and, $R$ being of class $C^1$, $R'(\alpha)=0$. By \eqref{relazione norme L3} and \eqref{delta}, $\int_{L_\alpha}^0t^2\,\delta(t)\,dt=0$. As in the proof of Theorem \ref{monotonia del raggio}, $\delta$ satisfies the assumptions of Lemma \ref{lemmino}, and Lemma \ref{lemmino strict} gives $\delta\equiv0$. In particular $\delta(0)=|\Omega|-|B_{R(\alpha)}|=0$, so that $B_{R(\alpha)}=\Omega^\sharp$, and $\Omega$ is an ellipse by item (1).

(2) We argue as in item (3), with $\alpha=0$, without using the analyticity of $\partial\Omega$. By Theorem \ref{thm:no analyticity} and its proof, $R$ is nondecreasing and $R(\beta)\le R_\sigma$ on $[0,\sigma_1(\Omega))$; hence $R(0)=R_\sigma$ implies $R'(0)=0$ and $\int_{L_0}^0t^2\,\delta(t)\,dt=0$, where now $\delta=\mu_{U_0}-\mu_{V_0}$. Since $\alpha=0$, the weight $1+\alpha ct$ is identically $1$ and, setting $F(c)=\int_{L_0}^c\delta(t)\,dt$, Lemma \ref{uno piu alpha c t} (which does not use the analyticity of $\partial\Omega$) reads: $F(c)\ge0$ whenever $\delta(c)\ge0$. We claim that $F\ge0$ in $[L_0,0]$. Indeed $F$ is of class $C^1$, $F(L_0)=F(0)=0$, and if $F$ attains its minimum at an interior point $c^*$, then $\delta(c^*)=F'(c^*)=0$, so that $F(c^*)\ge0$. Integrating by parts as in the remark following Lemma \ref{lemmino},
\[
0=\int_{L_0}^0t^2\,\delta(t)\,dt=2\int_{L_0}^0|t|\,F(t)\,dt,
\]
so that $F\equiv0$, that is $\delta\equiv0$. As in item (3), $B_{R(0)}=\Omega^\sharp$, and $\Omega$ is an ellipse by item (1).
\end{proof}

\begin{remark}
Item (3) holds also for negative values of $\alpha$, provided $\partial\Omega$ is analytic and every $\beta\in[\alpha,\sigma_1(\Omega))$ is non-degenerate for $\Omega$ and for $B_{R(\beta)}$. Without analyticity, the argument of item (2) does not extend to $\alpha\neq0$, because for $\alpha\neq0$ the conditions $T(c)\ge0$ involve a weight depending on $c$, and Lemma \ref{lemmino strict} requires a finite number of sign changes of $\delta$.
\end{remark}

\subsection{Further consequences}\label{sec:consequences}

The monotonicity of $R(\alpha)$ contains more information than the Kohler-Jobin inequality itself. First, the family of inequalities obtained for $\alpha>0$ improves the case $\alpha=0$.

\begin{corollary}\label{cor:chain}
Let $\Omega$ satisfy the standing assumptions and let $0\le\alpha\le\beta<\sigma_1(\Omega)$. Then
\[
\sigma_1(\Omega)\ \le\ \sigma_1(B_{R(\beta)})\ \le\ \sigma_1(B_{R(\alpha)})\ \le\ \sigma_1(B_{R(0)})\ \le\ \sigma_1(\Omega^\sharp),
\]
and $\sigma_1(B_{R(\beta)})\to\sigma_1(\Omega)$ as $\beta\to\sigma_1(\Omega)^-$. If $\Omega$ is not an ellipse, the first and the last inequality of the chain with $\alpha=\beta=0$ are strict.
\end{corollary}

\begin{proof}
The chain follows from Theorem \ref{thm:no analyticity} and from $\sigma_1(B_R)=\sigma_1(B_1)R^{-4}$; the limit is proved in Theorem \ref{thm: kohler jobin for MA}, whose proof only uses the monotonicity of $R$, and the strict inequalities follow from Theorem \ref{thm:rigidity}.
\end{proof}

Second, the sign of $R'(\alpha)$ and Corollary \ref{cor:minima} give two comparison results between $U_\alpha$ and the solution in the disk with the same generalized torsional rigidity.

\begin{corollary}\label{cor:norms}
Let $\Omega$ satisfy the standing assumptions, let $\alpha\in[0,\sigma_1(\Omega))$, and let $U_\alpha$ and $V_\alpha$ be the solutions of \eqref{Problem} in $\Omega$ and in $B_{R(\alpha)}$, so that $\|U_\alpha\|_{L^1(\Omega)}=\|V_\alpha\|_{L^1(B_{R(\alpha)})}$. Then
\[
\|U_\alpha\|_{L^3(\Omega)}\ \ge\ \|V_\alpha\|_{L^3(B_{R(\alpha)})},\qquad \|U_\alpha\|_{L^\infty(\Omega)}\ \ge\ \|V_\alpha\|_{L^\infty(B_{R(\alpha)})}.
\]
In particular, for $\alpha=0$: among the domains satisfying the standing assumptions with prescribed torsional rigidity, the $L^3$ and the $L^\infty$ norms of the Monge--Amp\`ere torsion function are minimized by disks.
\end{corollary}

\begin{proof}
By Theorem \ref{thm:no analyticity}, $R$ is nondecreasing on $[0,\sigma_1(\Omega))$; being of class $C^1$, it satisfies $R'\ge0$, and the first inequality follows from \eqref{relazione norme L3} and \eqref{dQdR}. The second one is Corollary \ref{cor:minima}, which does not use the analyticity of $\partial\Omega$.
\end{proof}

Finally, letting $\alpha\to\sigma_1(\Omega)$ we obtain reverse inequalities of  Chiti type for the Monge--Amp\`ere eigenfunctions (see also \cite{BT07}). For the Dirichlet Laplacian, the corresponding inequalities state that the ratios $\|\psi\|_{L^q}/\|\psi\|_{L^p}$, $q>p$, of the first eigenfunction are maximized by the ball with the same eigenvalue \cite{KJ,Chiti}; as for the Faber--Krahn inequality, the direction is reversed for the Monge--Amp\`ere operator.

\begin{corollary}\label{cor:eigenfunctions}
Let $\Omega$ satisfy the standing assumptions, let $\psi$ be a Monge--Amp\`ere eigenfunction of $\Omega$, and let $\phi$ be a Monge--Amp\`ere eigenfunction of the disk $B_{R_\sigma}$ with $\sigma_1(B_{R_\sigma})=\sigma_1(\Omega)$. Then
\[
\frac{\|\psi\|_{L^3(\Omega)}}{\|\psi\|_{L^1(\Omega)}}\ \ge\ \frac{\|\phi\|_{L^3(B_{R_\sigma})}}{\|\phi\|_{L^1(B_{R_\sigma})}},\qquad
\frac{\|\psi\|_{L^\infty(\Omega)}}{\|\psi\|_{L^1(\Omega)}}\ \ge\ \frac{\|\phi\|_{L^\infty(B_{R_\sigma})}}{\|\phi\|_{L^1(B_{R_\sigma})}}.
\]
\end{corollary}


\section{Appendix}
\subsection{Positivity and monotonicity of the functions $g_k$}

We use the notation of the proof of Lemma \ref{lemmino}: $P=c_0>c_1>\dots>c_{2m}=L$, $c_{-1}:=P$, $w_c(t)=1+\alpha ct>0$ for $c,t\in[L,0]$, $A_0\equiv0$ and, for $k=1,\dots,m$,
\[
g_k(t)=\frac{t^2-A_{k-1}(t)}{w_{c_{2k-2}}(t)},\qquad A_k(t)=A_{k-1}(t)+g_k(c_{2k-1})\,w_{c_{2k-2}}(t).
\]
Setting $\gamma_i=g_i(c_{2i-1})$, we have
\begin{equation}\label{Ak explicit}
A_{k}(t)=\sum_{i=1}^{k}\gamma_i\big(1+\alpha c_{2i-2}t\big),\qquad A_k'(t)=\alpha\sum_{i=1}^{k}\gamma_i\,c_{2i-2}.
\end{equation}

\begin{lemma}\label{lem:gk}
For every $k=1,\dots,m$, the function $g_k$ is nonnegative and nonincreasing in $[L,c_{2k-3}]$. In particular $\gamma_k\ge0$ and $A_k\ge0$.
\end{lemma}

\begin{proof}
We argue by induction on $k$.

\emph{Positivity.} For $k=1$, $g_1(t)=t^2/w_P(t)\ge0$. Let $k\ge2$ and assume the claim for $g_{k-1}$. For $t\in[L,c_{2k-3}]$ we have $t\le c_{2k-3}\le c_{2k-5}$, so that $g_{k-1}(t)\ge g_{k-1}(c_{2k-3})$, that is
\[
t^2\ \ge\ A_{k-2}(t)+g_{k-1}(c_{2k-3})\,w_{c_{2k-4}}(t)=A_{k-1}(t).
\]
Hence $g_k\ge0$ in $[L,c_{2k-3}]$; in particular $\gamma_k\ge0$, and $A_k\ge0$ as a sum of nonnegative terms.

\emph{Monotonicity.} Let $c=c_{2k-2}$ and $w=w_c$. By \eqref{Ak explicit} with $k-1$ in place of $k$, writing $S_0=\sum_{i<k}\gamma_i$ and $S_1=\sum_{i<k}\gamma_ic_{2i-2}$, we have $A_{k-1}(t)=S_0+\alpha S_1t$ and
\begin{align*}
w(t)^2\,g_k'(t)&=\big(2t-\alpha S_1\big)(1+\alpha ct)-\alpha c\big(t^2-S_0-\alpha S_1t\big)\\
&=\alpha c\,t^2+2t+\alpha\sum_{i=1}^{k-1}\gamma_i\big(c-c_{2i-2}\big).
\end{align*}
\begin{enumerate}
\item If $\alpha\ge0$: $\alpha ct^2\le0$, $2t\le0$ and, since $c=c_{2k-2}\le c_{2i-2}$ for $i\le k-1$ and $\gamma_i\ge0$, each term of the sum is nonpositive. Hence $g_k'\le0$ for every $t\le0$.
\item If $\alpha<0$: write $g_k=f_k/w$ with $f_k(t)=t^2-A_{k-1}(t)$. In $[L,c_{2k-3}]$ we have $f_k\ge0$ by the first part of the proof, $f_k'(t)=2t-\alpha S_1\le0$ because $\alpha S_1\ge0$, and $w>0$, $w'=\alpha c\ge0$. Hence $w^2g_k'=f_k'w-f_kw'\le0$.
\end{enumerate}
For $k=1$ the sums are empty, and the formula reduces to $w_P^2\,g_1'(t)=t\,(2+\alpha Pt)\le0$, since $2+\alpha Pt>w_P(t)>0$.
\end{proof}


\medskip\noindent\textbf{Acknowledgments.} This work has been partially
supported by Gruppo Nazionale per l'Analisi Matematica, la Probabilit\`a e
le loro Applicazioni (GNAMPA) of the Istituto Nazionale di Alta Matematica
(INdAM). B. B. was partially supported by FFR 2026, Universit\`a degli Studi di Palermo.


\end{document}